\documentclass[12pt,reqno]{amsart}
\usepackage{amscd,amssymb,amsmath,amsthm}
\usepackage[margin=1in]{geometry}
\usepackage{times}
\usepackage[T1]{fontenc}
\usepackage[utf8]{inputenc}
\usepackage{charter}
\usepackage{mathtools,cancel,marvosym}
\usepackage{url}
\usepackage{xcolor}
\definecolor{citationblue}{HTML}{004B87}
\definecolor{referenceblue}{HTML}{63BAFF}
\definecolor{reflavender}{HTML}{b5a2cb}
\definecolor{referencepink}{HTML}{B05276}
\usepackage[colorlinks=true,linkcolor=referencepink,citecolor=citationblue,urlcolor=referenceblue,linkbordercolor=reflavender,citebordercolor=citationblue,urlbordercolor=referenceblue]{hyperref}
\AddToHook{begindocument/end}{\hypersetup{pdfborder={0 0 1}}}

\usepackage{colonequals}

\newtheorem{thm}{Theorem}[section]
\newtheorem{lemma}[thm]{Lemma}
\newtheorem{prop}[thm]{Proposition}
\newtheorem{coro}[thm]{Corollary}
\theoremstyle{definition}
\newtheorem{defi}[thm]{Definition}
\newtheorem{eg}[thm]{Example}
\theoremstyle{plain}
\numberwithin{equation}{section}

\newtheorem{introtheorem}{Theorem}

\DeclareMathOperator{\qrep}{QRep}
\DeclareMathOperator{\QR}{QR}

\title{Group quasi-representations and stability}

\author[Lily Zhang]{Lily Zhang}
\address[Lily Zhang]{Department of Mathematics, Texas A\&M University}
\email{lilyzhang@tamu.edu}
\date{}
\hypersetup{pdftitle={Group quasi-representations and stability},pdfauthor={Lily Zhang}}

\begin{document}

\begin{abstract}
We study a quantitative stability question for quasi-representations of a countable discrete amenable group $\Gamma$. Given a finite set $F_0\subseteq\Gamma$ containing the identity $e$ and $0<\varepsilon_0<1$, there exist a finite set $F_1\supseteq F_0^2$ and constants $\varepsilon_1,C>0$ with the following property. For any two stably equivalent $k$-dimensional $(F_1,\varepsilon_1)$-quasi-representations $\varphi,\psi$ and every $0<\eta\leqslant1$, we can construct a common $(F_0,\varepsilon_0/2)$-quasi-representation $r$ of dimension at most $Ck/\eta$. There is a unitary $u$ such that $\|u(\varphi(g)\oplus r(g))u^*-(\psi(g)\oplus r(g))\|<\eta$ for every $g\in F_0^2$. We also obtain this dimension bound for quasi-representations with equal characters on a Rips complex of sufficiently large scale. The order $k/\eta$ is optimal whenever $F_0\ne\{e\}$.
\end{abstract}

\maketitle

\section{Introduction}\label{sec:intro}

\subsection{Background}

In homomorphism testing, we are given a map $f\colon G\to H$ between finite groups. We choose $x,y\in G$ independently and uniformly at random and check whether $f(xy)=f(x)f(y)$. Let $0<\varepsilon<1$ and suppose we need to change at least $\varepsilon|G|$ values of $f$ to obtain a homomorphism. Then $f(xy)\ne f(x)f(y)$ with probability at least $c(\varepsilon)>0$, no matter how large $G$ and $H$ are. Blum, Luby, and Rubinfeld studied this test for abelian groups \cite{BLR1993}. Ben-Or, Coppersmith, Luby, and Rubinfeld later proved this estimate for arbitrary finite groups \cite{BOCLR}.

Becker, Lubotzky, and Mosheiff studied a related test for finite systems of equations in permutations of $\{1,\ldots,n\}$. Given a tuple of permutations, we choose an equation and a point $i$ independently and uniformly at random. We evaluate the two sides to obtain permutations $\sigma$ and $\tau$. The check fails when $\sigma(i)\ne\tau(i)$. The proportion of such points is the normalized Hamming distance between $\sigma$ and $\tau$. Averaging this distance over the equations gives the probability that a single check fails.

We measure the distance between two tuples by summing the normalized Hamming distances between corresponding permutations. We call the system \emph{stable} if for every $\varepsilon>0$ there is a $\delta>0$ such that the following holds for every $n$. If the check fails with probability less than $\delta$, the given tuple is within distance $\varepsilon$ of an exact solution on the same set. For fixed $\varepsilon$, we can test a stable system with a number of independent checks that does not depend on $n$ \cite{BLM2023}.

For the commutation relation $xy=yx$, we compare $x(y(i))$ and $y(x(i))$. Arzhantseva and P\u{a}unescu proved that two permutations that almost commute in normalized Hamming distance are close to a commuting pair on the same set \cite[Corollary 6.5]{AP2015}. Are almost commuting unitary matrices close in operator norm to a commuting pair of the same size? Voiculescu constructed pairs $U_n,V_n\in U(n)$ such that $\|U_nV_n-V_nU_n\|\to0$. No sequence of commuting unitaries $A_n,B_n\in U(n)$ satisfies $\|U_n-A_n\|+\|V_n-B_n\|\to0$ \cite{Voiculescu1983}.

We consider quasi-representations in the operator norm $\|\cdot\|$. Let $\Gamma$ be a countable discrete group, and let $F\subseteq\Gamma$ be a finite set containing the identity $e$. Write $F^2\colonequals\{gh:g,h\in F\}$. For an integer $n\geqslant1$ and $\varepsilon>0$, a map $q\colon F^2\to U(n)$ with $q(e)=I_n$ is an $(F,\varepsilon)$-quasi-representation if
\begin{equation}\label{eq:introduction-multiplication-defect}
\|q(g)q(h)-q(gh)\|<\varepsilon
\end{equation}
for all $g,h\in F$. We denote the set of these maps by $\qrep(F,\varepsilon;n)$. We also allow $n=0$, with $U(0)$ the trivial group.

Connes, Gromov, and Moscovici used parallel transport in almost flat Hermitian bundles to construct quasi-representations of fundamental groups \cite{CGM1990}.\footnote{They introduced almost flat $K$-theory classes in their work on the Novikov conjecture. For finitely generated groups $\Gamma$ admitting a uniform embedding into Hilbert space, Yu proved the strong Novikov conjecture when $B\Gamma$ has a finite CW model \cite{Yu2000}. Skandalis, Tu, and Yu proved injectivity of the Baum--Connes assembly map with coefficients for countable groups admitting such an embedding \cite{STY2002}. Dadarlat used the dual assembly map and quasidiagonality to prove the existence of almost flat $K$-theory classes on classifying spaces \cite{Dadarlat2014}.} Let $X$ be a finite connected simplicial complex with fundamental group $\Gamma$. Choose $F$ as in the construction of Carri\'on and Dadarlat and take $\varepsilon>0$ sufficiently small. Each $q\in\qrep(F,\varepsilon;n)$ then defines an almost flat bundle $E_q$ over $X$. If $q$ is sufficiently close on $F$ to a unitary representation $\rho\colon\Gamma\to U(n)$, then $E_q$ is isomorphic to the flat bundle defined by $\rho$ \cite{CD2018}. In this case, the rational Chern classes of $E_q$ vanish in positive degrees \cite{DG2025}.

We next compare two quasi-representations whose associated bundles define the same $K$-theory class. Let $\Gamma$ be a torsion-free countable discrete amenable group. Dadarlat and Glebe prove that, for every finite set $F\subseteq\Gamma$ containing $e$ and every $\eta>0$, there exist a finite set $S\subseteq\Gamma$ containing $e$, a number $\delta>0$, and a compact subspace $Y$ of the classifying space $B\Gamma$ with the following property \cite[Theorem 1.2]{DG2025}. Let $k\geqslant1$ be an integer, and let $\varphi,\psi\colon\Gamma\to U(k)$ be maps whose restrictions to $S^2$ belong to $\qrep(S,\delta;k)$. If the vector bundles $E_\varphi^Y$ and $E_\psi^Y$ over $Y$ satisfy $[E_\varphi^Y]=[E_\psi^Y]$ in $K^0(Y)$, then there are an integer $\ell\geqslant1$, a map $q'\colon\Gamma\to U(\ell)$ with $q'|_{S^2}\in\qrep(S,\delta;\ell)$, and a unitary $u\in U(k+\ell)$ such that
\begin{equation}\label{eq:introduction-stable-comparison}
\max_{g\in F^2}\|u(\varphi(g)\oplus q'(g))u^*-(\psi(g)\oplus q'(g))\|<\eta.
\end{equation}
If $\Gamma$ is also residually finite, $q'$ can be chosen to be a unitary representation.

We now let $\Gamma$ be any countable discrete amenable group. Following Weinberger, Wu, and Yu \cite{WWY92}, we call two $(F,\varepsilon)$-quasi-representations stably equivalent if their direct sums with the same $(F,\varepsilon)$-quasi-representation are joined by a continuous path of $(F,\varepsilon)$-quasi-representations. Continuity of the path means norm continuity at each $g\in F^2$.

Let $\varphi,\psi\in\qrep(F,\varepsilon;k)$ be stably equivalent. By the subdivision argument in the proof of \cite[Proposition 3.8]{WWY92}, there is $0<\delta<\varepsilon$ with the following property. For every $\eta>0$, there are an integer $\ell\geqslant0$, a common summand $q'\in\qrep(F,\delta;\ell)$, and a unitary $u\in U(k+\ell)$ satisfying \eqref{eq:introduction-stable-comparison}. If the original common summand has dimension $\ell_0$ and the subdivision has $m$ subintervals, then $\ell=\ell_0+(m-1)(k+\ell_0)$. Here $m$ depends on the chosen homotopy and on $\eta$.

For $\Gamma=\mathbb Z=\langle a\rangle$ and $F\colonequals \{e,a\}$, the representations determined by $\varphi(a)\colonequals I_k$ and $\psi(a)\colonequals -I_k$ are homotopic through unitary representations. If a common summand of dimension $\ell$ and a unitary $u$ satisfy \eqref{eq:introduction-stable-comparison}, then $2k<(k+\ell)\eta$ by the trace calculation in Example \ref{ex:optimal-order-z}.

\begin{center}
\textit{Given two stably equivalent quasi-representations and $\eta>0$, how large a common summand do we need for \eqref{eq:introduction-stable-comparison} to hold?}
\end{center}

\subsection{Main results}\label{sec:intro-main-result}

We choose $F_1$, $\varepsilon_1$, and the constant in the dimension bound independently of $k$ and $\eta$.

\begin{introtheorem}[Theorem \ref{thm:quantitative-stable-equivalence}]\label{thm:intro}
Let $\Gamma$ be a countable discrete amenable group. Let $F_0\subseteq\Gamma$ be a finite set containing the identity, and let $0<\varepsilon_0<1$. There exist a finite subset $F_1\supseteq F_0^2$, a number $0<\varepsilon_1\leqslant\varepsilon_0/2$, and a constant $C>0$ with the following property.

Let $k\geqslant1$ be an integer, and let $\varphi,\psi\colon F_1^2\to U(k)$ be stably equivalent $(F_1,\varepsilon_1)$-quasi-representations. For every $0<\eta\leqslant1$, there exist an integer $\ell\geqslant0$, an $(F_0,\varepsilon_0/2)$-quasi-representation $q'\colon F_0^2\to U(\ell)$, and a unitary $u\in U(k+\ell)$ such that
\begin{equation}\label{eq:intro-dimension-bound}
\ell\leqslant C\frac{k}{\eta}
\end{equation}
and
\begin{equation}\label{eq:intro-unitary-comparison}
\max_{g\in F_0^2}\left\|u\bigl(\varphi(g)\oplus q'(g)\bigr)u^*-\bigl(\psi(g)\oplus q'(g)\bigr)\right\|<\eta.
\end{equation}
\end{introtheorem}

For the lower bound, we allow any map $q'\colon F_0^2\to U(\ell)$ as the common summand.

\begin{introtheorem}[Theorem \ref{thm:optimal-order}]\label{thm:intro-optimal-order}
Let $\Gamma$ be a countable discrete group. Let $F_0,F_1\subseteq\Gamma$ be finite sets with $\{e\}\subsetneq F_0$ and $F_0^2\subseteq F_1$. Fix $0<\varepsilon_1<1/2$. There is a constant $c=c(\varepsilon_1)>0$ such that for every integer $k\geqslant1$ there are homotopic $(F_1,\varepsilon_1)$-quasi-representations $\varphi,\psi\colon F_1^2\to U(k)$ with the following property.

Let $0<\eta\leqslant c$, and let $\ell$ be a nonnegative integer. If a map $q'\colon F_0^2\to U(\ell)$ and a unitary $u\in U(k+\ell)$ satisfy \eqref{eq:intro-unitary-comparison}, then
\begin{equation}\label{eq:intro-optimal-lower-bound}
\ell>c\frac{k}{\eta}.
\end{equation}
\end{introtheorem}

Give $\Gamma$ a proper metric invariant under right translations. For $d\geqslant0$, the Rips complex $P_d(\Gamma)$ has vertex set $\Gamma$, and a finite set of vertices spans a simplex if its diameter is at most $d$. Under the hypotheses of Definition \ref{def:character}, the character $\chi_d([q])$ of a quasi-representation $q$ at scale $d$ is the class of an associated $\Gamma$-equivariant vector bundle in $K^0_\Gamma(P_d(\Gamma))$.

For amenable $\Gamma$, we choose $d_0>0$ and, for each $d\geqslant d_0$, a finite set $F_d\subseteq\Gamma$ and a number $\varepsilon_d>0$, independently of $k$ and $\eta$. We obtain \eqref{eq:intro-unitary-comparison} with $\ell\leqslant Ck/\eta$ for every $0<\eta\leqslant1$ whenever $\varphi,\psi\in\qrep(F_d,\varepsilon_d;k)$ satisfy
\[
\chi_d([\varphi])=\chi_d([\psi]).
\]
We deduce this in Corollary \ref{cor:character-dimension} from Theorem \ref{thm:intro} and \cite[Theorem 1.2(i)]{WWY92}.

\subsection{Outline of the proofs}\label{sec:intro-proof}

For the upper bound, we first prove a linear dimension bound for $\eta=\varepsilon_0/8$. Suppose that no such bound exists. We choose increasing finite sets $S_j\supseteq F_0^2$ with $\bigcup_jS_j=\Gamma$ and positive numbers $\delta_j<\varepsilon_0/16$ with $\delta_j\to0$. For each $j$, we choose stably equivalent maps $\varphi_j,\psi_j\in\qrep(S_j,\delta_j;k_j)$. For this pair, \eqref{eq:intro-unitary-comparison} fails with $\eta=\varepsilon_0/8$ for every common $(F_0,\varepsilon_0/16)$-quasi-representation of dimension at most $jk_j$ and every unitary.

We extend both maps by the identity matrix outside $S_j^2$. For every fixed $g,h\in\Gamma$, we have $\|\varphi_j(g)\varphi_j(h)-\varphi_j(gh)\|\to0$, and likewise for $\psi_j$. Let $B$ be the quotient of $\prod_j M_{k_j}(\mathbb C)$ by the ideal of sequences whose norms go to zero. The two sequences then define unital $*$-homomorphisms from the full group $C^*$-algebra $C^*(\Gamma)$ to $B$.

For each $j$, stable equivalence gives a homotopy between $\varphi_j$ and $\psi_j$ after adding a common summand. We use these homotopies to prove that the two homomorphisms induce the same maps on ordinary $K$-theory and on $K$-theory with finite coefficients.

Since $\Gamma$ is amenable, $C^*(\Gamma)=C_r^*(\Gamma)$. By \cite[Corollary C]{TWW2017}, this algebra is quasidiagonal. Choose a faithful unital quasidiagonal representation $\sigma\colon C^*(\Gamma)\to\mathcal B(\mathcal H)$ as in Lemma \ref{lem:quasidiagonal-representation}. We add the representation $x\mapsto\sigma(x)\otimes1_B$ to each of the two homomorphisms into $B$. By \cite[Theorem 5.1(ii)]{Dadarlat2000}, these two direct sums are properly approximately unitarily equivalent.

Choose a projection $p$ of finite rank as in the proof of Lemma \ref{lem:finite-rank-compression}, and let $a=\operatorname{rank}p$. For every $g\in F_0^2$, the operator $p\sigma(g)p$ on $p\mathcal H$ is invertible. Let $\pi(g)$ be the unitary factor in its polar decomposition. We identify $p\mathcal H$ unitarily with $\mathbb C^a$. The unitaries $\pi(g)$ then define an $(F_0,\varepsilon_0/16)$-quasi-representation $\pi$. For the chosen sequences, $p$, $\pi$, and $a$ are independent of $j$. In the $j$th coordinate, the common summand $g\mapsto\pi(g)\otimes I_{k_j}$ has dimension $ak_j$. For all sufficiently large $j$, the direct sums satisfy \eqref{eq:intro-unitary-comparison} with $\eta=\varepsilon_0/8$ after unitary conjugation. Since $ak_j\leqslant jk_j$ for $j\geqslant a$, this contradicts the choice of $\varphi_j,\psi_j$.

By the linear bound, we can choose a common summand of dimension at most $C_0k$, where $C_0$ depends on $\Gamma,F_0,\varepsilon_0$. After conjugating one of the two direct sums by a unitary, we join it to the other by a path $H$ of $(F_0,\varepsilon_0/2)$-quasi-representations. For all $s,t\in[0,1]$, this path satisfies
\[
\max_{g\in F_0^2}\|H(t)(g)-H(s)(g)\|\leqslant\pi|t-s|.
\]
For $0<\eta\leqslant1$, divide $[0,1]$ into $m\colonequals1+\lfloor\pi/\eta\rfloor$ equal subintervals with endpoints $t_0,\ldots,t_m$. Since $\pi/m<\eta$, we obtain \eqref{eq:intro-unitary-comparison} by adding $H(t_1),\ldots,H(t_{m-1})$ to the common summand and cyclically permuting the blocks. Each $H(t_i)$ has dimension at most $(C_0+1)k$, so $\ell\leqslant m(C_0+1)k\leqslant Ck/\eta$.

For the lower bound, we construct homotopic quasi-representations $\varphi,\psi$ of dimension $k$ such that
\[
\left|\operatorname{Tr}(\varphi(g))-\operatorname{Tr}(\psi(g))\right|=2k\sin(\varepsilon_1/8)
\]
for some $g\in F_0\setminus\{e\}$. Using unitary invariance and additivity of the trace, we apply $|\operatorname{Tr}(A)|\leqslant n\|A\|$ with $n=k+\ell$ to obtain the lower bound in Theorem \ref{thm:intro-optimal-order}.

\subsection{Organization of the article}\label{sec:intro-organization}

We define stable equivalence and the character of a quasi-representation in \S\,\ref{sec:prelim}. In \S\,\ref{sec:compression}, we use the results of \S\,\ref{sec:quotient} to prove the linear dimension bound. In \S\,\ref{sec:main}, we prove Theorem \ref{thm:intro}, deduce the bound for quasi-representations with equal characters, and prove that the order $k/\eta$ is optimal when $F_0\ne\{e\}$.


\subsection*{Acknowledgments}

I am deeply grateful to my advisor, Professor Guoliang Yu, for proposing this topic, for fruitful discussions, and for his comments on the methods used in this article. I also thank Chenxi Wang for helpful discussions.

I developed the proofs and arguments myself. I used ChatGPT to identify useful references and later to polish the writing, check the references and arguments, and resolve conflicts in notation. I take full responsibility for all the arguments in this article.

\section{Preliminaries}
\label{sec:prelim}

We define quasi-representations, stable equivalence, and the character of a quasi-representation. We recall the definition of $K$-theory with finite coefficients and use holomorphic functional calculus to construct an idempotent from an approximate idempotent.

\subsection{Quasi-representations and stable equivalence}

Let $\Gamma$ be a countable discrete group. We follow Weinberger, Wu, and Yu \cite[Section 3]{WWY92} for the definitions of quasi-representation and stable equivalence. As in \cite[Introduction]{DG2025}, we require every $n$-dimensional quasi-representation $q$ to satisfy $q(e)=I_n$.

\begin{defi}\label{def:quasi-representation}
Let $F\subseteq\Gamma$ be a finite set containing the identity, and write $F^2\colonequals \{gh:g,h\in F\}$. For $n\in\mathbb N$ and $\varepsilon>0$, a unital map $q\colon F^2\to U(n)$ is an $n$-dimensional $(F,\varepsilon)$-quasi-representation if
\begin{equation}\label{eq:section-2-display-01}
\|q(g)q(h)-q(gh)\|<\varepsilon
\end{equation}
for all $g,h\in F$. Here $\mathbb N\colonequals \{0,1,2,\ldots\}$, and $U(0)$ denotes the trivial group.
\end{defi}

We denote the set of all such maps by $\qrep(F,\varepsilon;n)$ and give it the topology inherited from $U(n)^{F^2}$. Taking the disjoint union over all dimensions, we write
\begin{equation}\label{eq:section-2-display-02}
\qrep(F,\varepsilon)\colonequals \bigsqcup_{n=0}^\infty \qrep(F,\varepsilon;n).
\end{equation}
We give $\qrep(F,\varepsilon)$ the disjoint union topology. Every continuous path in this space therefore has constant dimension.

We also call a unital map $q\colon\Gamma\to U(n)$ an $(F,\varepsilon)$-quasi-representation if its restriction to $F^2$ belongs to $\qrep(F,\varepsilon;n)$. If $F'\subseteq\Gamma$ is a finite set containing $F$ and $0<\varepsilon'\leqslant\varepsilon$, restriction to $F^2$ defines a continuous map
\begin{equation}\label{eq:section-2-display-03}
\begin{aligned}
\qrep(F',\varepsilon';n) &\longrightarrow \qrep(F,\varepsilon;n) \\
q &\longmapsto q|_{F^2}.
\end{aligned}
\end{equation}
Let $q\in\qrep(F',\varepsilon';m)$ and $r\in\qrep(F',\varepsilon';n)$. For each $g\in(F')^2$, we have $(q\oplus r)(g)=q(g)\oplus r(g)$.

\begin{defi}\label{def:homotopy-unitary-equivalence}
Let $n\in\mathbb N$ and let $q_0,q_1\in\qrep(F,\varepsilon;n)$.
\begin{enumerate}
\item We say that $q_0$ and $q_1$ are \emph{homotopic} if there is a continuous path $H\colon[0,1]\to\qrep(F,\varepsilon;n)$ with $H(0)=q_0$ and $H(1)=q_1$. We write $q_0\stackrel{h}{\sim}q_1$. 
\item For $\eta>0$, we say that $q_0$ and $q_1$ are \emph{$\eta$-unitarily equivalent} if there is a unitary $V\in U(n)$ such that
\begin{equation}
\|q_1(g)-Vq_0(g)V^*\|<\eta
\end{equation}
for every $g\in F^2$. For $\eta=0$, we require a unitary $V\in U(n)$ such that $q_1(g)=Vq_0(g)V^*$ for every $g\in F^2$. In both cases we write $q_0\stackrel{u}{\sim}_\eta q_1$.
\end{enumerate}
\end{defi}

\begin{defi}\label{def:stable-equivalence}
We say that $q_0,q_1\in\qrep(F,\varepsilon)$ are \emph{stably equivalent} if there is an $r\in\qrep(F,\varepsilon)$ such that $q_0\oplus r\stackrel{h}{\sim}q_1\oplus r$. 
\end{defi}

\begin{prop}[{\cite[Proposition 3.8]{WWY92}}]\label{prop:stable-equivalence-characterization}
Let $\Gamma$ be a countable discrete group, let $F\subseteq\Gamma$ be a finite set containing the identity, and let $\varepsilon>0$. Two maps $q_0,q_1\in\qrep(F,\varepsilon)$ are stably equivalent if and only if there exists $0<\delta<\varepsilon$ such that for every $\eta>0$ there is an $r_\eta\in\qrep(F,\delta)$ satisfying
\begin{equation}
q_0\oplus r_\eta\stackrel{u}{\sim}_\eta q_1\oplus r_\eta.
\end{equation}
\end{prop}

\begin{proof}
Let $H$ be a homotopy from $q_0\oplus r$ to $q_1\oplus r$. Since $F$ is finite and $H$ is continuous on the compact interval $[0,1]$, we may choose $0<\delta<\varepsilon$ such that
\begin{equation}\label{eq:stable-homotopy-uniform-bound}
\max_{t\in[0,1]}\max_{g,h\in F}\|H(t)(g)H(t)(h)-H(t)(gh)\|<\delta.
\end{equation}
The map $r$ is a direct summand of $H(0)$, so $r\in\qrep(F,\delta)$. For $\eta>0$, uniform continuity of $H$ gives a subdivision $0=t_0<\cdots<t_m=1$ such that $\max_{g\in F^2}\|H(t_j)(g)-H(t_{j-1})(g)\|<\eta$ for every $1\leqslant j\leqslant m$. For the common summand we take
\begin{equation}
r_\eta\colonequals r\oplus\bigoplus_{j=1}^{m-1}H(t_j).
\end{equation}
Each summand belongs to $\qrep(F,\delta)$, so $r_\eta\in\qrep(F,\delta)$. After a cyclic permutation of the blocks of $q_1\oplus r_\eta$, the corresponding blocks of the two direct sums are $H(t_{j-1})$ and $H(t_j)$ for $1\leqslant j\leqslant m$. Thus $q_0\oplus r_\eta\stackrel{u}{\sim}_\eta q_1\oplus r_\eta$.

Conversely, suppose that for some $0<\delta<\varepsilon$ the stated comparison holds for every $\eta>0$. Since $F$ is finite, we may increase $\delta$ within $(0,\varepsilon)$ so that $q_0,q_1\in\qrep(F,\delta)$. Each $r_\eta$ still belongs to $\qrep(F,\delta)$. We choose
\begin{equation}\label{eq:stable-characterization-small-eta}
0<\eta<\min\left\{2,\frac{\varepsilon-\delta}{3}\right\}.
\end{equation}
Let $p\colonequals q_0\oplus r_\eta$ and $q\colonequals q_1\oplus r_\eta$. There is a unitary $V$ such that
\begin{equation}
\|Vp(g)V^*-q(g)\|<\eta \qquad\text{for all }g\in F^2.
\end{equation}
Choose a continuous path of unitaries $V_t$ from $I$ to $V$. Then $t\mapsto V_t p V_t^*$ joins $p$ to $VpV^*$ in $\qrep(F,\delta)$. By Lemma \ref{lem:principal-logarithm} below, there is a path from $VpV^*$ to $q$ in $\qrep(F,\delta+3\eta)$. Since $\delta+3\eta<\varepsilon$, concatenating the two paths gives a homotopy from $p$ to $q$ in $\qrep(F,\varepsilon)$.
\end{proof}

In the proof of Theorem \ref{thm:quantitative-stable-equivalence}, we subdivide the logarithmic path used in \cite[proof of Lemma 3.7]{WWY92}. To choose the number of subintervals, we need a bound on the distance between its values at two parameters $s,t\in[0,1]$.

\begin{lemma}\label{lem:principal-logarithm}
Let $\Gamma$ be a countable discrete group, and let $F\subseteq\Gamma$ be a finite set containing the identity. Let $n\in\mathbb N$, $\delta>0$, and $0<\rho<2$. Suppose that $q\in\qrep(F,\delta;n)$ and that $p\colon F^2\to U(n)$ is a unital map satisfying $\|p(g)-q(g)\|<\rho$ for every $g\in F^2$.

If $n=0$, let $H$ be the constant path at $p=q$. If $n\geqslant1$, let
\begin{equation}\label{eq:section-2-display-09}
H(t)(g)\colonequals q(g)\exp\bigl((1-t)\log(q(g)^*p(g))\bigr)
\end{equation}
for $t\in[0,1]$ and $g\in F^2$, where $\log$ denotes the principal logarithm. Then $H$ is a continuous path from $p$ to $q$ in $\qrep(F,\delta+3\rho;n)$. For all $s,t\in[0,1]$, we have
\begin{align}
\max_{g\in F^2}\|H(t)(g)-q(g)\| &< \rho, \label{eq:section-2-display-10}\\
\max_{g\in F^2}\|H(t)(g)-H(s)(g)\| &\leqslant \pi|t-s|. \label{eq:logarithm-path-lipschitz}
\end{align}
\end{lemma}

\begin{proof}
Suppose that $n\geqslant1$. For $g\in F^2$, let $w_g\colonequals q(g)^*p(g)$. Since $w_g$ is unitary and $\|w_g-I_n\|=\|p(g)-q(g)\|<\rho<2$, we have $-1\notin\operatorname{spec}(w_g)$. On the compact set $\operatorname{spec}(w_g)$, the principal logarithm is continuous and takes values in $i(-\pi,\pi)$. By continuous functional calculus,
\begin{equation}
(\log w_g)^*=-\log w_g,\qquad \|\log w_g\|=\max_{z\in\operatorname{spec}(w_g)}|\log z|<\pi.
\end{equation}
Thus $H(t)(g)$ is unitary for every $t\in[0,1]$. By \eqref{eq:section-2-display-09}, we have $H(0)=p$ and $H(1)=q$. Since $w_e=I_n$, we also have $H(t)(e)=I_n$ for every $t\in[0,1]$.

For $s,t\in[0,1]$, continuous functional calculus and the inequality $|e^{ix}-e^{iy}|\leqslant |x-y|$ for real $x,y$ give
\begin{equation}
\begin{aligned}
\max_{g\in F^2}\|H(t)(g)-H(s)(g)\|
&=\max_{g\in F^2}\bigl\|e^{(1-t)\log w_g}-e^{(1-s)\log w_g}\bigr\|\\
&\leqslant |t-s|\max_{g\in F^2}\|\log w_g\|\leqslant\pi|t-s|.
\end{aligned}
\end{equation}

For $t\in[0,1]$ and $-\pi<\theta<\pi$, we have
\begin{equation}
|e^{i(1-t)\theta}-1|=2\sin\bigl((1-t)|\theta|/2\bigr)\leqslant 2\sin(|\theta|/2)=|e^{i\theta}-1|.
\end{equation}
Applying continuous functional calculus to $w_g$, we obtain $\|H(t)(g)-q(g)\|\leqslant\|w_g-I_n\|=\|p(g)-q(g)\|$. Since $F^2$ is finite,
\begin{equation}
\max_{g\in F^2}\|H(t)(g)-q(g)\|\leqslant\max_{g\in F^2}\|p(g)-q(g)\|<\rho.
\end{equation}

For $g,h\in F$ and $t\in[0,1]$, the triangle inequality and unitarity give
\begin{equation}\label{eq:logarithm-multiplication-estimate}
\begin{aligned}
\|H(t)(g)H(t)(h)-H(t)(gh)\|
&\leqslant \|H(t)(g)-q(g)\|+\|H(t)(h)-q(h)\|\\
&\quad+\|q(g)q(h)-q(gh)\|+\|q(gh)-H(t)(gh)\|\\
&<\delta+3\rho.
\end{aligned}
\end{equation}
Here we used $q\in\qrep(F,\delta;n)$ and \eqref{eq:section-2-display-10}, since $g,h,gh\in F^2$. Thus $H(t)\in\qrep(F,\delta+3\rho;n)$ for every $t\in[0,1]$.
\end{proof}

\begin{lemma}\label{lem:homotopy-subdivision}
Let $\Gamma$ be a countable discrete group, and let $F\subseteq\Gamma$ be a finite set containing the identity. For $\varepsilon>0$ and $k,\ell_0\in\mathbb N$, let $\varphi,\psi\in\qrep(F,\varepsilon;k)$ and $\tau\in\qrep(F,\varepsilon;\ell_0)$. Write $N\colonequals k+\ell_0$.

Let $V_0\in U(N)$, and let $H\colon[0,1]\to\qrep(F,\varepsilon;N)$ be a continuous path with endpoints
\begin{equation}\label{eq:subdivision-endpoints}
H(0)=V_0(\varphi\oplus\tau)V_0^*,\qquad H(1)=\psi\oplus\tau.
\end{equation}
For $\eta>0$, suppose that $0=t_0<\cdots<t_m=1$ is a subdivision of $[0,1]$ such that
\begin{equation}\label{eq:subdivision-increments}
\max_{g\in F^2}\|H(t_i)(g)-H(t_{i-1})(g)\|<\eta \qquad\text{for }1\leqslant i\leqslant m.
\end{equation}

Define $q'$ and $\ell$ by
\begin{equation}\label{eq:subdivision-dimension}
q'\colonequals \tau\oplus\bigoplus_{i=1}^{m-1}H(t_i),\qquad \ell\colonequals \ell_0+(m-1)N=mN-k.
\end{equation}
Then $q'\in\qrep(F,\varepsilon;\ell)$, and there is a unitary $u\in U(k+\ell)$ such that
\begin{equation}\label{eq:subdivision-comparison}
\max_{g\in F^2}\bigl\|u(\varphi(g)\oplus q'(g))u^*-(\psi(g)\oplus q'(g))\bigr\|<\eta.
\end{equation}
\end{lemma}

\begin{proof}
By unitality, $q'(e)=I_{\ell_0}\oplus\bigoplus_{i=1}^{m-1}I_N=I_\ell$. For $g,h\in F$, we have
\begin{equation}
\begin{aligned}
q'(g)q'(h)-q'(gh)
&=\bigl(\tau(g)\tau(h)-\tau(gh)\bigr)\\
&\quad\oplus\bigoplus_{i=1}^{m-1}\bigl(H(t_i)(g)H(t_i)(h)-H(t_i)(gh)\bigr).
\end{aligned}
\end{equation}
The norm of this direct sum is the maximum of the norms of its diagonal blocks. Thus $q'\in\qrep(F,\varepsilon;\ell)$.

If $m=1$, then $q'=\tau$ and $\ell=\ell_0$. With $u\colonequals V_0$, \eqref{eq:subdivision-comparison} follows from \eqref{eq:subdivision-endpoints} and \eqref{eq:subdivision-increments}.

Suppose that $m\geqslant2$. Since $k+\ell=mN$, we identify $\mathbb C^{k+\ell}$ with $\bigoplus_{j=0}^{m-1}\mathbb C^N$. For $x_0,\ldots,x_{m-1}\in\mathbb C^N$, let
\begin{equation}\label{eq:block-unitary}
V(x_0,\ldots,x_{m-1})\colonequals (x_{m-1},V_0x_0,x_1,\ldots,x_{m-2}).
\end{equation}
The operator $V$ is a composition of $V_0\oplus I_{(m-1)N}$ and a permutation of the summands, so it is unitary. For $m=2$, the formula is $V(x_0,x_1)=(x_1,V_0x_0)$. For $g\in F^2$, \eqref{eq:subdivision-endpoints} and \eqref{eq:subdivision-dimension} give
\begin{equation}\label{eq:sampled-block-identities}
\begin{aligned}
V(\varphi(g)\oplus q'(g))V^*
&=H(t_{m-1})(g)\oplus H(t_0)(g)\oplus\bigoplus_{i=1}^{m-2}H(t_i)(g),\\\psi(g)\oplus q'(g)
&=H(t_m)(g)\oplus\bigoplus_{i=1}^{m-1}H(t_i)(g).
\end{aligned}
\end{equation}
By \eqref{eq:sampled-block-identities} and \eqref{eq:subdivision-increments},
\begin{equation}\label{eq:sampled-block-comparison}
\begin{aligned}
&\max_{g\in F^2}\bigl\|V(\varphi(g)\oplus q'(g))V^*-(\psi(g)\oplus q'(g))\bigr\|\\
&\qquad=\max_{1\leqslant i\leqslant m}\max_{g\in F^2}\|H(t_{i-1})(g)-H(t_i)(g)\|<\eta.
\end{aligned}
\end{equation}
Taking $u\colonequals V$ proves \eqref{eq:subdivision-comparison}.
\end{proof}

If $H_0$ and $H_1$ are paths in $\qrep(F,\varepsilon)$, then $t\mapsto H_0(t)\oplus H_1(t)$ is also a path in $\qrep(F,\varepsilon)$. Thus direct sum is well defined on homotopy classes.

Let $q_0\in\qrep(F,\varepsilon;m)$ and $q_1\in\qrep(F,\varepsilon;n)$. Since $U(m+n)$ is path connected, we may choose a path $U_t$ in $U(m+n)$ with
\begin{equation}
U_0=I_{m+n},\qquad U_1(x,y)=(y,x) \quad\text{for }x\in\mathbb C^m,\ y\in\mathbb C^n.
\end{equation}
By \eqref{eq:section-2-display-01} and unitary invariance of the operator norm, the path $t\mapsto U_t(q_0\oplus q_1)U_t^*$ lies in $\qrep(F,\varepsilon;m+n)$. Its endpoints are $q_0\oplus q_1$ and $q_1\oplus q_0$. Thus the homotopy classes in $\qrep(F,\varepsilon)$ form an abelian semigroup under direct sum.

\begin{defi}\label{def:QR}
We denote the Grothendieck group of this semigroup by $\QR(F,\varepsilon)$. For $q\in\qrep(F,\varepsilon)$, we write $[q]$ for its class in $\QR(F,\varepsilon)$.
\end{defi}

By the definition of the Grothendieck group, for $q_0,q_1\in\qrep(F,\varepsilon)$ we have
\begin{equation}\label{eq:stable-class-homotopy}
[q_0]=[q_1]\quad\Longleftrightarrow\quad q_0\oplus r\stackrel{h}{\sim}q_1\oplus r\quad\text{for some }r\in\qrep(F,\varepsilon).
\end{equation}

Let $F\subseteq F'$ and $0<\varepsilon'\leqslant\varepsilon$. If $H$ is a path in $\qrep(F',\varepsilon';n)$, then $t\mapsto H(t)|_{F^2}$ is a path in $\qrep(F,\varepsilon;n)$ by continuity of the restriction map in \eqref{eq:section-2-display-03}. For $q_0,q_1\in\qrep(F',\varepsilon')$, we have $(q_0\oplus q_1)|_{F^2}=(q_0|_{F^2})\oplus(q_1|_{F^2})$. So we obtain the restriction homomorphism
\begin{equation}\label{eq:qr-restriction}
\begin{aligned}
\QR(F',\varepsilon') &\longrightarrow \QR(F,\varepsilon)\\
[q_0]-[q_1] &\longmapsto [q_0|_{F^2}]-[q_1|_{F^2}].
\end{aligned}
\end{equation}

\subsection{The character}
Fix a proper metric on $\Gamma$ invariant under right translations, and write $B(e,R)$ for the closed ball of radius $R$ about $e$.

For $d\geqslant0$, the Rips complex $P_d(\Gamma)$ has vertex set $\Gamma$. A finite set of vertices spans a simplex if its diameter is at most $d$. Right translation defines a proper cocompact $\Gamma$-action \cite[Section 2.2]{WWY92}.

A $\Gamma$-vector bundle over $P_d(\Gamma)$ is a finite-dimensional complex vector bundle equipped with a continuous action of $\Gamma$ by vector bundle automorphisms covering the action on $P_d(\Gamma)$. Isomorphisms of $\Gamma$-vector bundles are $\Gamma$-equivariant bundle isomorphisms.

We write $K_\Gamma^0(P_d(\Gamma))$ for the Grothendieck group of the abelian semigroup of isomorphism classes of these bundles, with addition given by direct sum \cite[Section 2.4]{WWY92}.

\begin{defi}[{\cite[Definition 4.7 and Corollary 4.9]{WWY92}}]\label{def:character}
Let $d\geqslant0$, let $F\supseteq B(e,4d)$ be finite, and let $0<\varepsilon<1/4$. For an integer $n\geqslant0$ and $q\in\qrep(F,\varepsilon;n)$, apply the construction of \cite[Proposition 4.6]{WWY92} to $q|_{B(e,4d)^2}$ to obtain a continuous $\Gamma$-equivariant family of projections of rank $n$ on $\ell^2(\Gamma)\otimes\mathbb C^n$, indexed by $P_d(\Gamma)$. The \emph{character} of $q$ at scale $d$ is the class in $K_\Gamma^0(P_d(\Gamma))$ of the vector bundle formed by the ranges of these projections.
\end{defi}

The bundle construction respects direct sums and homotopies \cite[Proposition\nobreakspace{}4.8]{WWY92}. Hence it defines a homomorphism
\begin{equation}\label{eq:character-map}
\chi_d\colon\QR(F,\varepsilon)\longrightarrow K_\Gamma^0(P_d(\Gamma)).
\end{equation}
For $q\in\qrep(F,\varepsilon)$, $\chi_d([q])$ is the character of $q$ at scale $d$.

Fix $d\geqslant0$. If $B(e,4d)\subseteq F\subseteq F'$, $0<\varepsilon'\leqslant\varepsilon<1/4$, and $q\in\qrep(F',\varepsilon')$, then
\begin{equation}\label{eq:character-fixed-scale}
\chi_d([q|_{F^2}])=\chi_d([q]).
\end{equation}
The domain of $\chi_d$ on the left is $\QR(F,\varepsilon)$ and its domain on the right is $\QR(F',\varepsilon')$. In both cases we use $q|_{B(e,4d)^2}$ to construct the bundle.


\subsection{\texorpdfstring{$K$}{K}-theory with finite coefficients}

In Section \ref{sec:quotient}, we construct two $*$-homomorphisms from the full group $C^*$-algebra $C^*(\Gamma)$ and compare their induced maps on $K$-theory. 

Recall that $C^*(\Gamma)$ is the completion of the complex group algebra $\mathbb C[\Gamma]$ in the norm $\|a\|_{\max}\colonequals \sup_\pi\|\pi(a)\|$. Each unitary representation $\pi$ of $\Gamma$ extends linearly to $\mathbb C[\Gamma]$. We take the supremum over all such $\pi$. 

If $B$ is a unital $C^*$-algebra, every group homomorphism $\Gamma\to U(B)$ extends uniquely to a unital $*$-homomorphism $C^*(\Gamma)\to B$ \cite[Section 1.5]{Willett2026}.

For a $C^*$-algebra $A$, we write $K_*(A)\colonequals K_0(A)\oplus K_1(A)$. Suppose that $A$ is unital. Every element of $K_0(A)$ is a difference $[p]-[q]$, where $p$ and $q$ are projections in matrix algebras over $A$. Every element of $K_1(A)$ is represented by a unitary in a matrix algebra over $A$ \cite[Proposition 2.2.9 and Remark 2.5.5]{WY2020}.

For finite coefficients, we take the ordinary $K$-groups of a tensor product. Let $A$ and $D$ be $C^*$-algebras and let $\alpha\colon A\to\mathcal B(\mathcal H)$ and $\beta\colon D\to\mathcal B(\mathcal K)$ be faithful representations, that is, injective $*$-homomorphisms. On the algebraic tensor product $A\odot D$, the spatial norm is given by
\begin{equation}
\left\|\sum_{j=1}^m a_j\otimes d_j\right\|_{\min}\colonequals \left\|\sum_{j=1}^m\alpha(a_j)\otimes\beta(d_j)\right\|_{\mathcal B(\mathcal H\otimes\mathcal K)}.
\end{equation}
This norm is independent of the choice of $\alpha$ and $\beta$. We write $A\otimes D$ for the completion of $A\odot D$ in this norm. This is the spatial, or minimal, tensor product \cite[Proposition 1.8.9 and Definition 1.8.10]{WY2020}. A $C^*$-algebra $A$ is \emph{nuclear} if, for every $C^*$-algebra $D$, the spatial norm is the unique $C^*$-norm on the algebraic tensor product $A\odot D$ \cite[Remark 1.8.14]{WY2020}.

Taking $D=\mathbb C$ gives the ordinary $K$-groups of $A$, since $a\otimes\lambda\mapsto\lambda a$ identifies $A\otimes\mathbb C$ with $A$. For coefficients in $\mathbb Z/s$, where $s\geqslant2$ is an integer, we use the Cuntz algebra $\mathcal O_{s+1}$. This is the universal unital $C^*$-algebra generated by isometries $S_1,\ldots,S_{s+1}$ satisfying $\sum_{j=1}^{s+1}S_jS_j^*=1$ \cite{Cuntz1977}. By \cite[Examples 2.1.12 and 2.5.4]{WY2020} and \cite[Theorems 3.7 and 3.8]{Cuntz1981}, we have
\begin{equation}
\begin{aligned}
K_0(\mathbb C)&\cong\mathbb Z, & K_1(\mathbb C)&=0,\\
K_0(\mathcal O_{s+1})&\cong\mathbb Z/s, & K_1(\mathcal O_{s+1})&=0.
\end{aligned}
\end{equation}

\begin{defi}[{\cite[Definition 3.9]{Willett2026}}]\label{def:total-K-theory}
Let $A$ be a $C^*$-algebra and let $s\geqslant2$ be an integer. For $i=0,1$, we define the $K$-groups of $A$ with coefficients in $\mathbb Z/s$ by
\begin{equation}\label{eq:section-2-display-13}
K_i(A;\mathbb Z/s)\colonequals K_i(A\otimes\mathcal O_{s+1}).
\end{equation}
\end{defi}

Let $\varphi\colon A\to B$ be a $*$-homomorphism. On elementary tensors, we have $(\varphi\otimes\operatorname{id}_{\mathcal O_{s+1}})(a\otimes d)=\varphi(a)\otimes d$. Applying $K_i$, we obtain the induced homomorphism
\begin{equation}
(\varphi\otimes\operatorname{id}_{\mathcal O_{s+1}})_*\colon K_i(A;\mathbb Z/s)\longrightarrow K_i(B;\mathbb Z/s).
\end{equation}

\subsection{Holomorphic functional calculus}

Let $A$ be a unital $C^*$-algebra and let $x\in A$ satisfy $\|x^2-x\|<1/4$. By the spectral mapping theorem for polynomials, $\lambda^2-\lambda\in\operatorname{spec}(x^2-x)$ for every $\lambda\in\operatorname{spec}(x)$. Hence
\begin{equation}\label{eq:approximate-idempotent-spectrum}
|\lambda|\,|\lambda-1|\leqslant\|x^2-x\|<\frac14.
\end{equation}
It follows that $|\lambda|<1/2$ or $|\lambda-1|<1/2$. In particular, the circle $|z-1|=1/2$ is disjoint from $\operatorname{spec}(x)$. Following \cite[discussion before Definition 2.1]{Dadarlat2012}, we define
\begin{equation}\label{eq:riesz-correction}
\kappa(x)\colonequals \frac{1}{2\pi i}\int_{|z-1|=1/2}(z1_A-x)^{-1}\,dz,
\end{equation}
where the circle is oriented counterclockwise.

Let $\chi$ be the characteristic function of $\{z\in\mathbb C:\operatorname{Re}z>1/2\}$. This function is zero on $|z|<1/2$ and one on $|z-1|<1/2$. Thus $\chi$ is holomorphic on a neighborhood of $\operatorname{spec}(x)$. By holomorphic functional calculus \cite[Theorem 1.4.6 and Example 1.4.7]{WY2020}, we have $\kappa(x)=\chi(x)$ and
\begin{equation}
\kappa(x)^2=(\chi^2)(x)=\chi(x)=\kappa(x).
\end{equation}

\begin{lemma}\label{lem:riesz-perturbation}
Let $A$ and $B$ be unital $C^*$-algebras. Suppose that $x\in A$ satisfies $\|x^2-x\|<1/4$. For every unital $*$-homomorphism $\varphi\colon A\to B$, we have $\kappa(\varphi(x))=\varphi(\kappa(x))$. If $y\in B$ satisfies $\|y^2-y\|<1/4$, then $\kappa(x\oplus y)=\kappa(x)\oplus\kappa(y)$.

Let $f\in C([0,1],A)$ satisfy $\|f(t)^2-f(t)\|<1/4$ for every $t\in[0,1]$. Then $\kappa(f)$ is continuous in norm and takes values in the idempotents of $A$. We have $\kappa(f)(t)=\kappa(f(t))$ for every $t\in[0,1]$.

If $x\in A$ is a positive contraction with $\|x^2-x\|<1/4$, then $\kappa(x)$ is the spectral projection $\mathbf{1}_{(1/2,\infty)}(x)$ \cite[Example 1.4.4]{WY2020}. Moreover,
\begin{equation}\label{eq:projection-correction-bound}
\|\kappa(x)-x\|\leqslant 2\|x^2-x\|.
\end{equation}

Let $x,y\in A$, and suppose that $M,\delta,\eta\geqslant0$ satisfy
\begin{equation}\label{eq:section-2-display-16}
\|x\|\leqslant M,\qquad \|x^2-x\|\leqslant\delta,\qquad \|x-y\|\leqslant\eta,\qquad \delta+(2M+1)\eta+\eta^2<\frac14.
\end{equation}
Then $\|y^2-y\|<1/4$ and $[\kappa(x)]=[\kappa(y)]$ in $K_0(A)$.
\end{lemma}

\begin{proof}
Since $\varphi$ is contractive,
\begin{equation}
\|\varphi(x)^2-\varphi(x)\|=\|\varphi(x^2-x)\|\leqslant\|x^2-x\|<\frac14.
\end{equation}
For $|z-1|=1/2$, the element $z1_A-x$ is invertible by \eqref{eq:approximate-idempotent-spectrum}. Since $\varphi$ is unital, we have
\begin{equation}
\varphi\bigl((z1_A-x)^{-1}\bigr)=\bigl(\varphi(z1_A-x)\bigr)^{-1}=(z1_B-\varphi(x))^{-1}.
\end{equation}
Since $\varphi$ is bounded and linear, \eqref{eq:riesz-correction} gives
\begin{equation}
\begin{aligned}
\varphi(\kappa(x))
&=\frac{1}{2\pi i}\int_{|z-1|=1/2}\varphi\bigl((z1_A-x)^{-1}\bigr)\,dz\\
&=\kappa(\varphi(x)).
\end{aligned}
\end{equation}

If $y\in B$ satisfies $\|y^2-y\|<1/4$, then
\begin{equation}
\|(x\oplus y)^2-(x\oplus y)\|=\max\{\|x^2-x\|,\|y^2-y\|\}<\frac14.
\end{equation}
For $|z-1|=1/2$, both $z1_A-x$ and $z1_B-y$ are invertible. Since multiplication in $A\oplus B$ is componentwise,
\begin{equation}
\bigl(z1_{A\oplus B}-(x\oplus y)\bigr)^{-1}=(z1_A-x)^{-1}\oplus(z1_B-y)^{-1}.
\end{equation}
Integrating in each coordinate, we obtain $\kappa(x\oplus y)=\kappa(x)\oplus\kappa(y)$.

Since $t\mapsto\|f(t)^2-f(t)\|$ is continuous on the compact interval $[0,1]$,
\begin{equation}
\|f^2-f\|=\max_{t\in[0,1]}\|f(t)^2-f(t)\|<\frac14.
\end{equation}
Thus $\kappa(f)$ is an idempotent in $C([0,1],A)$. Evaluation at each $t\in[0,1]$ is a unital $*$-homomorphism, so
\begin{equation}
\kappa(f)(t)=\kappa(f(t)).
\end{equation}
Thus each $\kappa(f(t))$ is an idempotent in $A$, and $t\mapsto\kappa(f(t))$ is continuous in norm.

Let $x\in A$ be a positive contraction with $\|x^2-x\|<1/4$. Since $\operatorname{spec}(x)\subseteq[0,1]$ and $1/2\notin\operatorname{spec}(x)$ by \eqref{eq:approximate-idempotent-spectrum}, we have $\kappa(x)=\mathbf{1}_{(1/2,\infty)}(x)$. For every $\lambda\in\operatorname{spec}(x)$,
\begin{equation}
\bigl|\mathbf{1}_{(1/2,\infty)}(\lambda)-\lambda\bigr|=\min\{\lambda,1-\lambda\}\leqslant 2\lambda(1-\lambda).
\end{equation}
By continuous functional calculus,
\begin{equation}
\begin{aligned}
\|\kappa(x)-x\|
&=\max_{\lambda\in\operatorname{spec}(x)}\bigl|\mathbf{1}_{(1/2,\infty)}(\lambda)-\lambda\bigr|\\
&\leqslant 2\max_{\lambda\in\operatorname{spec}(x)}\lambda(1-\lambda)=2\|x^2-x\|.
\end{aligned}
\end{equation}

Finally, suppose that $x,y\in A$ satisfy \eqref{eq:section-2-display-16}. Write $d\colonequals y-x$ and let $x_t\colonequals x+td$ for $t\in[0,1]$. Then
\begin{equation}
\begin{aligned}
x_t^2-x_t &= x^2-x+t(xd+dx-d)+t^2d^2,\\
\|x_t^2-x_t\| &\leqslant \|x^2-x\|+t(2\|x\|+1)\|d\|+t^2\|d\|^2\\
&\leqslant \delta+(2M+1)\eta+\eta^2<\frac14.
\end{aligned}
\end{equation}
Thus the idempotents $\kappa(x_t)$ vary continuously in norm from $\kappa(x)$ to $\kappa(y)$. 
\end{proof}

\section{Stable homotopies and \texorpdfstring{$K$}{K}-theory}
\label{sec:quotient}

For each $j$, let $\varphi_j$ and $\psi_j$ be stably equivalent quasi-representations. Under the hypotheses of Section \ref{sec:quotient-lifts}, the sequences $(\varphi_j)_j$ and $(\psi_j)_j$ define two $*$-homomorphisms from $C^*(\Gamma)$ into a quotient of a product of matrix algebras. In Lemma \ref{lem:quotient-k-theory}, we use the stable homotopies and the Choi--Effros lifting theorem to prove that the two homomorphisms induce the same maps on ordinary $K$-theory and on $K$-theory with finite coefficients.

\subsection{Completely positive lifts}\label{sec:quotient-lifts}

Let $\Gamma$ be a countable discrete amenable group. Let $(S_j)$ be an increasing sequence of finite subsets containing the identity, with $\bigcup_jS_j=\Gamma$, and let $(\delta_j)$ be a sequence of positive numbers with $\lim_{j\to\infty}\delta_j=0$. Suppose that $k_j\geqslant1$ and
\begin{equation}\label{eq:section-3-display-01}
\varphi_j,\psi_j\in\qrep(S_j,\delta_j;k_j), \qquad[\varphi_j]=[\psi_j]\quad\text{in }\QR(S_j,\delta_j).
\end{equation}
Let
\begin{equation}\label{eq:section-3-display-02}
B\colonequals \frac{\prod_jM_{k_j}(\mathbb C)}{\bigoplus_jM_{k_j}(\mathbb C)}.
\end{equation}
The product consists of bounded sequences $(x_j)_j$, with coordinatewise operations and norm $\|(x_j)_j\|\colonequals \sup_j\|x_j\|$. The direct sum is the closed two-sided ideal consisting of sequences with $\lim_{j\to\infty}\|x_j\|=0$. We use the same conventions for products and direct sums of $C^*$-algebras below. In each such quotient, we have
\begin{equation}\label{eq:quotient-norm}
\|[(x_j)_j]\|=\limsup_{j\to\infty}\|x_j\|.
\end{equation}

By \eqref{eq:stable-class-homotopy}, choose an $(S_j,\delta_j)$-quasi-representation $\tau_j$ and a continuous path from $\varphi_j\oplus\tau_j$ to $\psi_j\oplus\tau_j$. Write $\ell_j\colonequals \dim\tau_j$. If $\ell_j=0$, add the trivial representation on $\mathbb C$ to $\tau_j$ and to every map in the path. Thus we may assume that $\ell_j\geqslant1$ and write the path as
\begin{equation}\label{eq:section-3-display-03}
H_j\colon [0,1]\longrightarrow\qrep(S_j,\delta_j;k_j+\ell_j).
\end{equation}
We extend these maps to $\Gamma$. For every $g\notin S_j^2$ and every $t\in[0,1]$, set
\begin{equation}\label{eq:section-3-display-04}
\begin{aligned}
\varphi_j(g)&\colonequals I_{k_j}, & \psi_j(g)&\colonequals I_{k_j},\\
\tau_j(g)&\colonequals I_{\ell_j}, & H_j(t)(g)&\colonequals I_{k_j+\ell_j}.
\end{aligned}
\end{equation}
For every $g\in\Gamma$, the map $t\mapsto H_j(t)(g)$ is continuous, and
\begin{equation}\label{eq:stable-homotopy-endpoints}
\begin{aligned}
H_j(0)(g)&=\varphi_j(g)\oplus\tau_j(g),\\
H_j(1)(g)&=\psi_j(g)\oplus\tau_j(g).
\end{aligned}
\end{equation}

For fixed $g,h\in\Gamma$, we have $g,h\in S_j$ for all sufficiently large $j$. Then
\begin{equation}\label{eq:matrix-multiplicativity}
\|\varphi_j(g)\varphi_j(h)-\varphi_j(gh)\|<\delta_j\longrightarrow0.
\end{equation}
The same estimate holds for $\psi_j$ and $\tau_j$. For the paths, we have
\begin{equation}\label{eq:path-multiplicativity}
\sup_{t\in[0,1]}\|H_j(t)(g)H_j(t)(h)-H_j(t)(gh)\|\leqslant\delta_j\longrightarrow0.
\end{equation}

For each $g\in\Gamma$, define
\begin{equation}\label{eq:section-3-display-05}
\dot\varphi(g)\colonequals[(\varphi_j(g))_j],\qquad \dot\psi(g)\colonequals[(\psi_j(g))_j].
\end{equation}
By \eqref{eq:matrix-multiplicativity}, these maps are group homomorphisms into $U(B)$. By the universal property of the full group $C^*$-algebra, they extend to unital $*$-homomorphisms
\begin{equation}\label{eq:section-3-display-06}
\dot\varphi,\dot\psi\colon C^*(\Gamma)\longrightarrow B.
\end{equation}
Applying the same argument to $\tau_j$, we obtain a unital $*$-homomorphism
\begin{equation}\label{eq:section-3-display-07}
\begin{aligned}
C^*(\Gamma) &\longrightarrow \frac{\prod_jM_{\ell_j}(\mathbb C)}{\bigoplus_jM_{\ell_j}(\mathbb C)},\\
g &\longmapsto [(\tau_j(g))_j].
\end{aligned}
\end{equation}

Give $C([0,1],M_{k_j+\ell_j}(\mathbb C))$ the supremum norm defined by
\begin{equation}
\|f\|_\infty\colonequals \sup_{t\in[0,1]}\|f(t)\|.
\end{equation}
For each $g\in\Gamma$, the paths $t\mapsto H_j(t)(g)$ have supremum norm one, so their sequence belongs to the product of these algebras. The direct sum consists of sequences $(f_j)_j$ with $\|f_j\|_\infty\to0$. By \eqref{eq:path-multiplicativity}, we therefore obtain a unital $*$-homomorphism
\begin{equation}\label{eq:section-3-display-08}
\begin{aligned}
C^*(\Gamma) &\longrightarrow \frac{\prod_jC([0,1],M_{k_j+\ell_j}(\mathbb C))}{\bigoplus_jC([0,1],M_{k_j+\ell_j}(\mathbb C))},\\
g &\longmapsto [(t\mapsto H_j(t)(g))_j].
\end{aligned}
\end{equation}

Let $T\colon A\to D$ be a linear map between $C^*$-algebras. We call $T$ \emph{completely positive} if, for every integer $n\geqslant1$, the map
\begin{equation}
\begin{aligned}
M_n(A) &\longrightarrow M_n(D),\\
{[a_{rs}]} &\longmapsto [T(a_{rs})]
\end{aligned}
\end{equation}
sends positive elements to positive elements. Every unital completely positive map is contractive. If $T$ is a $*$-homomorphism, then the displayed map is a $*$-homomorphism for every $n$, so $T$ is completely positive.

\begin{thm}[{Choi--Effros \cite[Corollary 3.11]{ChoiEffros1976}}]\label{thm:choi-effros-lifting}
Let $A$ be a separable unital nuclear $C^*$-algebra, let $D$ be a unital $C^*$-algebra, and let $J\subset D$ be a proper closed two-sided ideal. Let $\pi\colon D\to D/J$ be the quotient map.

For every unital completely positive map $\rho\colon A\to D/J$, there is a unital completely positive map $\widetilde\rho\colon A\to D$ such that $\pi\circ\widetilde\rho=\rho$.
\end{thm}

Since $\Gamma$ is countable and amenable, $C^*(\Gamma)$ is separable and nuclear. By Theorem \ref{thm:choi-effros-lifting}, the homomorphisms in \eqref{eq:section-3-display-06}, \eqref{eq:section-3-display-07}, and \eqref{eq:section-3-display-08} admit unital completely positive lifts with components
\begin{equation}\label{eq:section-3-display-09}
\begin{aligned}
\Phi_j,\Psi_j &\colon C^*(\Gamma)\longrightarrow M_{k_j}(\mathbb C),\\
R_j &\colon C^*(\Gamma)\longrightarrow M_{\ell_j}(\mathbb C),\\
L_j &\colon C^*(\Gamma)\longrightarrow C([0,1],M_{k_j+\ell_j}(\mathbb C)).
\end{aligned}
\end{equation}
The coordinate projections are unital $*$-homomorphisms, so each component is unital and completely positive. For $a\in C^*(\Gamma)$ and $g\in\Gamma$, we have
\begin{equation}\label{eq:lift-classes}
\begin{aligned}
[(\Phi_j(a))_j]&=\dot\varphi(a),
&[(\Psi_j(a))_j]&=\dot\psi(a),\\
[(R_j(g))_j]&=[(\tau_j(g))_j],
&[(L_j(g))_j]&=[(t\mapsto H_j(t)(g))_j].
\end{aligned}
\end{equation}

\begin{lemma}\label{lem:completely-positive-lift-estimates}
Let $\Phi_j,\Psi_j,R_j$, and $L_j$ be the coordinate maps in \eqref{eq:section-3-display-09}. For every $g\in\Gamma$, we have
\begin{equation}\label{eq:lift-approximation}
\begin{aligned}
\|\Phi_j(g)-\varphi_j(g)\|&\longrightarrow0,
&\|\Psi_j(g)-\psi_j(g)\|&\longrightarrow0,\\
\|R_j(g)-\tau_j(g)\|&\longrightarrow0,
&\sup_{t\in[0,1]}\|L_j(g)(t)-H_j(t)(g)\|&\longrightarrow0.
\end{aligned}
\end{equation}
For every $a,b\in C^*(\Gamma)$, we have
\begin{equation}\label{eq:lift-multiplicativity}
\begin{aligned}
\|\Phi_j(ab)-\Phi_j(a)\Phi_j(b)\|&\longrightarrow0,\\
\|\Psi_j(ab)-\Psi_j(a)\Psi_j(b)\|&\longrightarrow0,\\
\|R_j(ab)-R_j(a)R_j(b)\|&\longrightarrow0,\\
\sup_{t\in[0,1]}\|L_j(ab)(t)-L_j(a)(t)L_j(b)(t)\|&\longrightarrow0.
\end{aligned}
\end{equation}
At the endpoints, for every $a\in C^*(\Gamma)$, we have
\begin{equation}\label{eq:lift-endpoints}
\begin{aligned}
\|L_j(a)(0)-(\Phi_j(a)\oplus R_j(a))\|&\longrightarrow0,\\
\|L_j(a)(1)-(\Psi_j(a)\oplus R_j(a))\|&\longrightarrow0.
\end{aligned}
\end{equation}
\end{lemma}

\begin{proof}
Let $g\in\Gamma$. By \eqref{eq:section-3-display-05} and \eqref{eq:lift-classes}, the sequences $(\Phi_j(g))_j$ and $(\varphi_j(g))_j$ are both lifts of $\dot\varphi(g)$. Hence $\|\Phi_j(g)-\varphi_j(g)\|\longrightarrow0$. The other limits in \eqref{eq:lift-approximation} follow in the same way. 

Let $a,b\in C^*(\Gamma)$. Since $a\mapsto[(L_j(a))_j]$ is a $*$-homomorphism, we have
\begin{equation}\label{eq:section-3-display-10}
[(L_j(ab))_j]=[(L_j(a))_j][(L_j(b))_j]=[(L_j(a)L_j(b))_j].
\end{equation}
Likewise,
\begin{equation}\label{eq:section-3-display-11}
[(\Phi_j(ab))_j]=\dot\varphi(ab)=\dot\varphi(a)\dot\varphi(b)=[(\Phi_j(a)\Phi_j(b))_j].
\end{equation}
Hence $\|L_j(ab)-L_j(a)L_j(b)\|_\infty\longrightarrow0$ and $\|\Phi_j(ab)-\Phi_j(a)\Phi_j(b)\|\longrightarrow0$. The limits for $\Psi_j$ and $R_j$ in \eqref{eq:lift-multiplicativity} follow in the same way.

Let $g\in\Gamma$. By \eqref{eq:stable-homotopy-endpoints} and \eqref{eq:lift-approximation},
\begin{equation}\label{eq:section-3-display-12}
\begin{aligned}
&\|L_j(g)(0)-(\Phi_j(g)\oplus R_j(g))\|\\
&\quad\leqslant\|L_j(g)(0)-H_j(0)(g)\|+\|(\varphi_j(g)-\Phi_j(g))\oplus(\tau_j(g)-R_j(g))\|\\
&\quad\leqslant\sup_{t\in[0,1]}\|L_j(g)(t)-H_j(t)(g)\|+\max\{\|\varphi_j(g)-\Phi_j(g)\|,\|\tau_j(g)-R_j(g)\|\}\longrightarrow0.
\end{aligned}
\end{equation}
At the other endpoint,
\begin{equation}\label{eq:section-3-display-13}
\begin{aligned}
&\|L_j(g)(1)-(\Psi_j(g)\oplus R_j(g))\|\\
&\quad\leqslant\sup_{t\in[0,1]}\|L_j(g)(t)-H_j(t)(g)\|+\max\{\|\psi_j(g)-\Psi_j(g)\|,\|\tau_j(g)-R_j(g)\|\}\longrightarrow0.
\end{aligned}
\end{equation}
By linearity and the triangle inequality, \eqref{eq:lift-endpoints} holds for every $a=\sum_{g\in\Gamma}a_g g\in\mathbb C[\Gamma]$.

Let $a\in C^*(\Gamma)$ and $b\in\mathbb C[\Gamma]$. The maps $a\mapsto L_j(a)(0)$ and $a\mapsto\Phi_j(a)\oplus R_j(a)$ are contractive. Hence
\begin{equation}
\begin{aligned}
&\|L_j(a)(0)-(\Phi_j(a)\oplus R_j(a))\|\\
&\quad\leqslant 2\|a-b\|+\underbrace{\|L_j(b)(0)-(\Phi_j(b)\oplus R_j(b))\|}_{(\ast)}.
\end{aligned}
\end{equation}
Since $b\in\mathbb C[\Gamma]$, $(\ast)\longrightarrow0$ as $j\to\infty$. Thus
\begin{equation}
\limsup_{j\to\infty}\|L_j(a)(0)-(\Phi_j(a)\oplus R_j(a))\|\leqslant2\|a-b\|.
\end{equation}
Since $b\in\mathbb C[\Gamma]$ can be chosen arbitrarily close to $a$, the first limit in \eqref{eq:lift-endpoints} is zero. The second follows by the same argument at $t=1$.
\end{proof}

\subsection{Tensor products and projection classes}\label{sec:tensor-projection-classes}

We first prove two norm estimates for tensor products of unital completely positive maps. For each projection in Lemma \ref{lem:coefficient-projection-classes}, we use the estimates to prove that the two projection classes in \eqref{eq:coordinate-projection-classes} are equal for all sufficiently large $j$.

\begin{lemma}\label{lem:tensor-product-estimates}
Let $A$ and $D$ be unital $C^*$-algebras. For each $j\geqslant1$, let $A_j$ be a unital $C^*$-algebra and let $T_j\colon A\to A_j$ be a unital completely positive map. Each map $T_j\otimes\operatorname{id}_D$ on the algebraic tensor product extends to a unital completely positive map from $A\otimes D$ to $A_j\otimes D$.

\begin{enumerate}
\item[(i)] Suppose that, for every $a,b\in A$,
\begin{equation}\label{eq:tensor-multiplicativity-hypothesis}
\|T_j(ab)-T_j(a)T_j(b)\|\longrightarrow0.
\end{equation}
Then, for every projection $p\in A\otimes D$,
\begin{equation}\label{eq:tensor-projection-limit}
\left\|(T_j\otimes\operatorname{id}_D)(p)^2-(T_j\otimes\operatorname{id}_D)(p)\right\|\longrightarrow0.
\end{equation}
\item[(ii)] Let $S_j\colon A\to A_j$ be unital completely positive maps. Suppose that, for every $a\in A$,
\begin{equation}\label{eq:tensor-comparison-hypothesis}
\|T_j(a)-S_j(a)\|\longrightarrow0.
\end{equation}
Then, for every $x\in A\otimes D$,
\begin{equation}\label{eq:tensor-comparison-limit}
\|(T_j\otimes\operatorname{id}_D)(x)-(S_j\otimes\operatorname{id}_D)(x)\|\longrightarrow0.
\end{equation}
\end{enumerate}
\end{lemma}

\begin{proof}
Identify $A_j$ with a unital $C^*$-subalgebra of $\mathcal B(\mathcal H_j)$. By Stinespring's theorem \cite[Theorem 1 and Section 3]{Stinespring1955}, $T_j$ has the form
\begin{equation}\label{eq:tensor-stinespring-representation}
T_j(a)=V_j^*\pi_j(a)V_j
\end{equation}
for every $a\in A$, where $\pi_j$ is a unital $*$-representation of $A$ on a Hilbert space $\mathcal L_j$ and $V_j\colon\mathcal H_j\to\mathcal L_j$ is an isometry.

Identify $D$ with a unital $C^*$-subalgebra of $\mathcal B(\mathcal H_D)$, and let $I$ denote the identity on $\mathcal H_D$. By \cite[Remark 1.8.12]{WY2020}, $\pi_j\otimes\operatorname{id}_D$ extends to a unital $*$-representation of $A\otimes D$. For $x\in A\odot D$, we have by \eqref{eq:tensor-stinespring-representation}
\begin{equation}\label{eq:tensor-stinespring-compression}
(T_j\otimes\operatorname{id}_D)(x)=(V_j^*\otimes I)(\pi_j\otimes\operatorname{id}_D)(x)(V_j\otimes I).
\end{equation}
Since $V_j\otimes I$ is an isometry, this formula defines a unital completely positive map on $A\otimes D$. On $A\odot D$, its values belong to $A_j\odot D$. By continuity, its values on $A\otimes D$ belong to $A_j\otimes D$.

For (i), let $p\in A\otimes D$ be a projection. For a finite sum $x=\sum_\alpha a_\alpha\otimes d_\alpha$, we have
\begin{equation}\label{eq:section-3-display-28}
(T_j\otimes\operatorname{id}_D)(x)^2-(T_j\otimes\operatorname{id}_D)(x^2)=\sum_{\alpha,\beta}\bigl(T_j(a_\alpha)T_j(a_\beta)-T_j(a_\alpha a_\beta)\bigr)\otimes d_\alpha d_\beta.
\end{equation}
By \eqref{eq:tensor-multiplicativity-hypothesis},
\begin{equation}\label{eq:section-3-display-29}
\left\|(T_j\otimes\operatorname{id}_D)(x)^2-(T_j\otimes\operatorname{id}_D)(x^2)\right\|\leqslant\sum_{\alpha,\beta}\|T_j(a_\alpha)T_j(a_\beta)-T_j(a_\alpha a_\beta)\|\,\|d_\alpha d_\beta\|\longrightarrow0.
\end{equation}
Since $p^2=p$ and $\|p\|\leqslant1$,
\begin{equation}\label{eq:section-3-display-30}
\|x^2-p\|=\|x(x-p)+(x-p)p\|\leqslant(1+\|x\|)\|x-p\|.
\end{equation}
For elements $a,b$ of a $C^*$-algebra, we have $a^2-b^2=a(a-b)+(a-b)b$, so $\|a^2-b^2\|\leqslant(\|a\|+\|b\|)\|a-b\|$. By this inequality, contractivity, and \eqref{eq:section-3-display-30}, we obtain
\begin{equation}\label{eq:coefficient-density-estimate}
\begin{aligned}
&\left\|(T_j\otimes\operatorname{id}_D)(p)^2-(T_j\otimes\operatorname{id}_D)(p)\right\|\\
&\quad\leqslant\left\|(T_j\otimes\operatorname{id}_D)(p)^2-(T_j\otimes\operatorname{id}_D)(x)^2\right\|\\
&\qquad+\left\|(T_j\otimes\operatorname{id}_D)(x)^2-(T_j\otimes\operatorname{id}_D)(x^2)\right\|+\left\|(T_j\otimes\operatorname{id}_D)(x^2-p)\right\|\\
&\quad\leqslant 2(1+\|x\|)\|p-x\|+\left\|(T_j\otimes\operatorname{id}_D)(x)^2-(T_j\otimes\operatorname{id}_D)(x^2)\right\|.
\end{aligned}
\end{equation}
Given $\varepsilon>0$, choose $x\in A\odot D$ with $\|p-x\|<\min\{1,\varepsilon/12\}$. Then $\|x\|<2$, so $2(1+\|x\|)\|p-x\|<\varepsilon/2$. For this $x$, the last term in \eqref{eq:coefficient-density-estimate} is less than $\varepsilon/2$ for all sufficiently large $j$ by \eqref{eq:section-3-display-29}. This proves \eqref{eq:tensor-projection-limit}.

For (ii), fix $x\in A\otimes D$. For a finite sum $y=\sum_\alpha a_\alpha\otimes d_\alpha$, contractivity gives
\begin{equation}\label{eq:section-3-display-31}
\|(T_j\otimes\operatorname{id}_D)(x)-(S_j\otimes\operatorname{id}_D)(x)\|\leqslant 2\|x-y\|+\sum_\alpha\|T_j(a_\alpha)-S_j(a_\alpha)\|\,\|d_\alpha\|.
\end{equation}
Given $\varepsilon>0$, choose such a finite sum $y$ with $\|x-y\|<\varepsilon/4$. For this $y$, the sum over $\alpha$ in \eqref{eq:section-3-display-31} is less than $\varepsilon/2$ for all sufficiently large $j$ by \eqref{eq:tensor-comparison-hypothesis}. The norm in \eqref{eq:tensor-comparison-limit} is then less than $2\|x-y\|+\varepsilon/2<\varepsilon$. This proves (ii).
\end{proof}

For a unital $C^*$-algebra $D$ and $m\geqslant1$, we use the identification
\begin{equation}\label{eq:section-3-display-19}
M_m(\mathbb C)\otimes D\cong M_m(D).
\end{equation}
Taking $k_j$ in place of $m$ and $M_m(D)$ in place of $D$, we obtain
\begin{equation}\label{eq:section-3-display-20}
M_{k_j}(\mathbb C)\otimes M_m(D)\cong M_{k_jm}(D).
\end{equation}
For $(z_{uv})\in M_{k_j}(\mathbb C)$ and $d\in M_m(D)$, the isomorphism in \eqref{eq:section-3-display-20} is given by
\begin{equation}\label{eq:section-3-display-21}
(z_{uv})_{u,v=1}^{k_j}\otimes d\longmapsto
\begin{pmatrix}
z_{11}d&\cdots&z_{1k_j}d\\
\vdots&\ddots&\vdots\\
z_{k_j1}d&\cdots&z_{k_jk_j}d
\end{pmatrix}.
\end{equation}
For the lifts constructed in Section \ref{sec:quotient-lifts}, these identifications give
\begin{equation}\label{eq:section-3-display-22}
\begin{aligned}
\Phi_j\otimes\operatorname{id}_{M_m(D)}\colon C^*(\Gamma)\otimes M_m(D) &\longrightarrow M_{k_jm}(D),\\
a\otimes d &\longmapsto \bigl(\Phi_j(a)_{uv}d\bigr)_{u,v=1}^{k_j}.
\end{aligned}
\end{equation}

For the path algebra,
\begin{equation}\label{eq:section-3-display-24}
\begin{aligned}
C([0,1],M_{k_j+\ell_j}(\mathbb C))\otimes M_m(D)
&\cong C([0,1])\otimes M_{k_j+\ell_j}(\mathbb C)\otimes M_m(D)\\
&\cong C([0,1])\otimes M_{(k_j+\ell_j)m}(D)\\
&\cong C([0,1],M_{(k_j+\ell_j)m}(D)).
\end{aligned}
\end{equation}
Consequently,
\begin{equation}\label{eq:section-3-display-25}
\begin{aligned}
L_j\otimes\operatorname{id}_{M_m(D)}\colon C^*(\Gamma)\otimes M_m(D)
&\longrightarrow C([0,1],M_{(k_j+\ell_j)m}(D)),\\
a\otimes d&\longmapsto\left(t\longmapsto\bigl(L_j(a)(t)_{uv}d\bigr)_{u,v=1}^{k_j+\ell_j}\right).
\end{aligned}
\end{equation}
Under the matrix identifications,
\begin{equation}\label{eq:section-3-display-26}
(\Phi_j\oplus R_j)(a)\otimes d=(\Phi_j(a)\otimes d)\oplus(R_j(a)\otimes d).
\end{equation}
By linearity and continuity, for every $x\in C^*(\Gamma)\otimes M_m(D)$,
\begin{equation}\label{eq:section-3-display-27}
((\Phi_j\oplus R_j)\otimes\operatorname{id}_{M_m(D)})(x)=(\Phi_j\otimes\operatorname{id}_{M_m(D)})(x)\oplus(R_j\otimes\operatorname{id}_{M_m(D)})(x).
\end{equation}
The same identity holds with $\Psi_j$ in place of $\Phi_j$.

For $n\geqslant1$, the corner inclusion $d\mapsto\operatorname{diag}(d,0,\ldots,0)$ induces an isomorphism $K_0(D)\to K_0(M_n(D))$. We use its inverse to regard the class of a projection in $M_n(D)$ as an element of $K_0(D)$. For projections $p\in M_r(D)$ and $q\in M_s(D)$, we then have $[p\oplus q]=[p]+[q]$ in $K_0(D)$ \cite[Remark 2.1.15 and Proposition 2.2.9]{WY2020}.

\begin{lemma}\label{lem:coefficient-projection-classes}
Let $\Gamma$ be a countable discrete amenable group, and let $k_j,\ell_j\geqslant1$ for $j\geqslant1$. Let
\begin{equation}\label{eq:projection-class-map-domains}
\begin{aligned}
\Phi_j,\Psi_j&\colon C^*(\Gamma)\longrightarrow M_{k_j}(\mathbb C),\\
R_j&\colon C^*(\Gamma)\longrightarrow M_{\ell_j}(\mathbb C),\\
L_j&\colon C^*(\Gamma)\longrightarrow C([0,1],M_{k_j+\ell_j}(\mathbb C))
\end{aligned}
\end{equation}
be unital completely positive maps. Suppose that, for every $a,b\in C^*(\Gamma)$,
\begin{equation}\label{eq:projection-class-multiplicativity}
\begin{aligned}
\|\Phi_j(ab)-\Phi_j(a)\Phi_j(b)\|&\longrightarrow0,\\
\|\Psi_j(ab)-\Psi_j(a)\Psi_j(b)\|&\longrightarrow0,\\
\|R_j(ab)-R_j(a)R_j(b)\|&\longrightarrow0,\\\sup_{t\in[0,1]}\|L_j(ab)(t)-L_j(a)(t)L_j(b)(t)\|
&\longrightarrow0,
\end{aligned}
\end{equation}
and that, for every $a\in C^*(\Gamma)$,
\begin{equation}\label{eq:projection-class-endpoint-hypotheses}
\begin{aligned}
\|L_j(a)(0)-(\Phi_j(a)\oplus R_j(a))\|&\longrightarrow0,\\
\|L_j(a)(1)-(\Psi_j(a)\oplus R_j(a))\|&\longrightarrow0.
\end{aligned}
\end{equation}
Let $D=\mathbb C$, or let $D=\mathcal O_{s+1}$ for an integer $s\geqslant2$. Let $m\geqslant1$ and let $p$ be a projection in $C^*(\Gamma)\otimes M_m(D)$. For all sufficiently large $j$, the spectral projections below are well-defined and
\begin{equation}\label{eq:coordinate-projection-classes}
\left[\kappa\bigl((\Phi_j\otimes\operatorname{id}_{M_m(D)})(p)\bigr)\right]=\left[\kappa\bigl((\Psi_j\otimes\operatorname{id}_{M_m(D)})(p)\bigr)\right] \quad\text{in }K_0(D).
\end{equation}
\end{lemma}

\begin{proof}
Fix $D,m$, and $p$. By Lemma \ref{lem:tensor-product-estimates}(i) and \eqref{eq:projection-class-multiplicativity},
\begin{equation}\label{eq:coefficient-defect}
\sup_{t\in[0,1]}\left\|\bigl((L_j\otimes\operatorname{id}_{M_m(D)})(p)(t)\bigr)^2-(L_j\otimes\operatorname{id}_{M_m(D)})(p)(t)\right\|\longrightarrow0.
\end{equation}
The supremum over $t$ is the norm in the path algebra in \eqref{eq:section-3-display-24}. Applying the same part of the lemma to $\Phi_j,\Psi_j$, and $R_j$, we obtain
\begin{equation}\label{eq:coefficient-matrix-defects}
\begin{aligned}
&\left\|\bigl((\Phi_j\otimes\operatorname{id}_{M_m(D)})(p)\bigr)^2-(\Phi_j\otimes\operatorname{id}_{M_m(D)})(p)\right\|\longrightarrow0,\\
&\left\|\bigl((\Psi_j\otimes\operatorname{id}_{M_m(D)})(p)\bigr)^2-(\Psi_j\otimes\operatorname{id}_{M_m(D)})(p)\right\|\longrightarrow0,\\
&\left\|\bigl((R_j\otimes\operatorname{id}_{M_m(D)})(p)\bigr)^2-(R_j\otimes\operatorname{id}_{M_m(D)})(p)\right\|\longrightarrow0.
\end{aligned}
\end{equation}

The maps $a\mapsto L_j(a)(0)$ and $a\mapsto\Phi_j(a)\oplus R_j(a)$ are unital and completely positive. The same holds at $1$ with $\Psi_j$ in place of $\Phi_j$. By Lemma \ref{lem:tensor-product-estimates}(ii), \eqref{eq:projection-class-endpoint-hypotheses}, and \eqref{eq:section-3-display-25}, we obtain
\begin{equation}\label{eq:coefficient-endpoints}
\begin{aligned}
&\|(L_j\otimes\operatorname{id}_{M_m(D)})(p)(0)-((\Phi_j\oplus R_j)\otimes\operatorname{id}_{M_m(D)})(p)\|\longrightarrow0,\\
&\|(L_j\otimes\operatorname{id}_{M_m(D)})(p)(1)-((\Psi_j\oplus R_j)\otimes\operatorname{id}_{M_m(D)})(p)\|\longrightarrow0.
\end{aligned}
\end{equation}

Let $T_j$ be any of the maps $\Phi_j,\Psi_j,R_j,L_j$. By Lemma \ref{lem:tensor-product-estimates}, $(T_j\otimes\operatorname{id}_{M_m(D)})(p)$ is a positive contraction. To compare the endpoints with the direct sums in \eqref{eq:coefficient-endpoints}, we use \eqref{eq:section-2-display-16} with $M=1$. Choose $\delta,\eta>0$ such that $\delta+3\eta+\eta^2<1/4$. For all sufficiently large $j$, the norms in \eqref{eq:coefficient-defect} and \eqref{eq:coefficient-matrix-defects} are at most $\delta$, and both norms in \eqref{eq:coefficient-endpoints} are at most $\eta$.

By Lemma \ref{lem:riesz-perturbation},
\begin{equation}\label{eq:corrected-idempotent-path}
t\longmapsto\kappa\bigl((L_j\otimes\operatorname{id}_{M_m(D)})(p)(t)\bigr)
\end{equation}
is continuous in norm and takes values in the projections of $M_{(k_j+\ell_j)m}(D)$. Applying Lemma \ref{lem:riesz-perturbation} to the two pairs of operators in \eqref{eq:coefficient-endpoints}, we have
\begin{equation}\label{eq:corrected-endpoints}
\begin{aligned}
\left[\kappa\bigl((L_j\otimes\operatorname{id}_{M_m(D)})(p)(0)\bigr)\right]
&=\left[\kappa\bigl(((\Phi_j\oplus R_j)\otimes\operatorname{id}_{M_m(D)})(p)\bigr)\right],\\\left[\kappa\bigl((L_j\otimes\operatorname{id}_{M_m(D)})(p)(1)\bigr)\right]
&=\left[\kappa\bigl(((\Psi_j\oplus R_j)\otimes\operatorname{id}_{M_m(D)})(p)\bigr)\right]
\end{aligned}
\end{equation}
in $K_0(M_{(k_j+\ell_j)m}(D))$.

The endpoints of the path \eqref{eq:corrected-idempotent-path} represent the same class in $K_0(M_{(k_j+\ell_j)m}(D))$. Using \eqref{eq:corrected-endpoints}, \eqref{eq:section-3-display-27}, and $\kappa(x\oplus y)=\kappa(x)\oplus\kappa(y)$, we obtain
\begin{equation}\label{eq:section-3-display-33}
\begin{aligned}
&\left[\kappa\bigl((\Phi_j\otimes\operatorname{id}_{M_m(D)})(p)\bigr)\right]+\left[\kappa\bigl((R_j\otimes\operatorname{id}_{M_m(D)})(p)\bigr)\right]\\
&\quad=\left[\kappa\bigl((\Psi_j\otimes\operatorname{id}_{M_m(D)})(p)\bigr)\right]+\left[\kappa\bigl((R_j\otimes\operatorname{id}_{M_m(D)})(p)\bigr)\right]
\end{aligned}
\end{equation}
in $K_0(D)$. Subtracting $\left[\kappa\bigl((R_j\otimes\operatorname{id}_{M_m(D)})(p)\bigr)\right]$ from both sides proves \eqref{eq:coordinate-projection-classes}.
\end{proof}

\subsection{Equality of the induced \texorpdfstring{$K$}{K}-theory maps}\label{sec:quotient-coefficients}

In degree zero, we deduce equality of the induced homomorphisms from Lemma \ref{lem:coefficient-projection-classes} and the injectivity theorem of Dadarlat and Glebe. In degree one, we use the same theorem to show that $K_1(B)$ and $K_1(B\otimes\mathcal O_{s+1})$ vanish for every $s\geqslant2$.

Let $D$ be a separable unital nuclear $C^*$-algebra satisfying the universal coefficient theorem (UCT), and let $(k_j)_{j\geqslant1}$ be a sequence of positive integers. Write
\begin{equation}\label{eq:coefficient-quotient-algebra}
B\colonequals \frac{\prod_jM_{k_j}(\mathbb C)}{\bigoplus_jM_{k_j}(\mathbb C)}.
\end{equation}

For each $j$, let $\operatorname{pr}_j$ be the coordinate projection $(x_i)_i\mapsto x_j$. The $*$-homomorphism $\operatorname{pr}_j\otimes\operatorname{id}_D$ takes values in $M_{k_j}(\mathbb C)\otimes D$, which we identify with $M_{k_j}(D)$ as in \eqref{eq:section-3-display-19}. Since each of these homomorphisms is contractive \cite[Corollary 1.2.8]{WY2020}, we have $\sup_j\|(\operatorname{pr}_j\otimes\operatorname{id}_D)(z)\|\leqslant\|z\|$ for every $z\in\bigl(\prod_jM_{k_j}(\mathbb C)\bigr)\otimes D$. We therefore obtain the $*$-homomorphism
\begin{equation}\label{eq:coefficient-product-map}
\begin{aligned}
\Bigl(\prod_jM_{k_j}(\mathbb C)\Bigr)\otimes D &\longrightarrow \prod_jM_{k_j}(D),\\
(x_j)_j\otimes d &\longmapsto (x_j\otimes d)_j.
\end{aligned}
\end{equation}

Since $D$ is nuclear, we may apply \cite[II.9.6.6]{Blackadar2006} to the quotient in \eqref{eq:coefficient-quotient-algebra}. We obtain the $*$-isomorphism
\begin{equation}\label{eq:tensor-quotient-identification}
\begin{aligned}
\frac{\bigl(\prod_jM_{k_j}(\mathbb C)\bigr)\otimes D}{\bigl(\bigoplus_jM_{k_j}(\mathbb C)\bigr)\otimes D} &\xrightarrow{\ \cong\ } B\otimes D,\\
\bigl[(x_j)_j\otimes d\bigr] &\longmapsto \bigl[(x_j)_j\bigr]\otimes d.
\end{aligned}
\end{equation}

If $(x_j)_j\in\bigoplus_jM_{k_j}(\mathbb C)$ and $d\in D$, then $\|x_j\otimes d\|=\|x_j\|\,\|d\|\to0$. Thus $(x_j\otimes d)_j\in\bigoplus_jM_{k_j}(D)$. Since this direct sum is closed, it follows by linearity and continuity that \eqref{eq:coefficient-product-map} maps $\bigl(\bigoplus_jM_{k_j}(\mathbb C)\bigr)\otimes D$ into $\bigoplus_jM_{k_j}(D)$. Using \eqref{eq:tensor-quotient-identification}, we obtain the induced $*$-homomorphism
\begin{equation}\label{eq:coefficient-quotient-map}
\begin{aligned}
B\otimes D &\longrightarrow \frac{\prod_jM_{k_j}(D)}{\bigoplus_jM_{k_j}(D)},\\
\bigl[(x_j)_j\bigr]\otimes d &\longmapsto \bigl[(x_j\otimes d)_j\bigr].
\end{aligned}
\end{equation}

For $i=0,1$, we identify $K_i(M_{k_j}(D))$ with $K_i(D)$ using the upper left corner inclusion $D\to M_{k_j}(D)$ \cite[Remarks 2.1.15 and 2.5.7]{WY2020}. For $x\in K_i(\prod_j M_{k_j}(D))$, let $x_j\in K_i(D)$ be the image of $x$ under the map induced by the $j$th coordinate projection. We obtain the homomorphism
\begin{equation}
\begin{aligned}
K_i\!\left(\prod_jM_{k_j}(D)\right) &\longrightarrow \prod_jK_i(D),\\
x &\longmapsto (x_j)_j.
\end{aligned}
\end{equation}
The union of the finite partial sums is dense in $\bigoplus_jM_{k_j}(D)$. By continuity of $K$-theory \cite[Proposition 2.7.1]{WY2020}, the coordinate projections on the direct sum induce an isomorphism
\begin{equation}\label{eq:coordinate-direct-sum}
K_i\!\left(\bigoplus_jM_{k_j}(D)\right)\cong\bigoplus_jK_i(D).
\end{equation}

If a class from the direct sum maps to zero in $K_i(\prod_j M_{k_j}(D))$, then all its coordinates are zero. By \eqref{eq:coordinate-direct-sum}, the inclusion of the direct sum into the product therefore induces an injection in both degrees. Writing $q$ for the quotient map, we obtain from \cite[Theorem 2.6.5]{WY2020} the short exact sequence
\begin{equation}\label{eq:coordinate-quotient-exact}
0\longrightarrow\bigoplus_jK_i(D)\longrightarrow K_i\!\left(\prod_jM_{k_j}(D)\right)\xrightarrow{q_*}K_i\!\left(\frac{\prod_jM_{k_j}(D)}{\bigoplus_jM_{k_j}(D)}\right)\longrightarrow0.
\end{equation}
If $q_*(x)=q_*(y)$, then $x-y$ comes from $\bigoplus_jK_i(D)$ by \eqref{eq:coordinate-quotient-exact}, so $x_j=y_j$ for all but finitely many $j$. Since $q_*$ is surjective, we may define the homomorphism
\begin{equation}\label{eq:coordinate-group-homomorphism}
\begin{aligned}
K_i\!\left(\frac{\prod_jM_{k_j}(D)}{\bigoplus_jM_{k_j}(D)}\right) &\longrightarrow \frac{\prod_jK_i(D)}{\bigoplus_jK_i(D)},\\
q_*(x) &\longmapsto \bigl[(x_j)_j\bigr].
\end{aligned}
\end{equation}
We define the graded homomorphism
\begin{equation}\label{eq:coordinate-k-map}
\theta\colon K_*(B\otimes D)\longrightarrow\frac{\prod_jK_*(D)}{\bigoplus_jK_*(D)}
\end{equation}
by composing the map on $K$-theory induced by \eqref{eq:coefficient-quotient-map} with \eqref{eq:coordinate-group-homomorphism} in each degree.


Let $m\geqslant1$. When we replace $D$ by $M_m(D)$ in \eqref{eq:coefficient-quotient-map}, the domain is $B\otimes M_m(D)$, which we identify with $M_m(B\otimes D)$. For a projection $p\in M_m(B\otimes D)$, write $\bar p$ for its image under this homomorphism.

Choose a self-adjoint lift $(a_j)_j\in\prod_jM_{k_jm}(D)$ of $\bar p$. Let $f(t)\colonequals \max\{0,\min\{t,1\}\}$ and $y_j\colonequals f(a_j)$. Each $y_j$ is a positive contraction, and $[(y_j)_j]=f(\bar p)=\bar p$. Since $[(y_j^2-y_j)_j]=\bar p^2-\bar p=0$, we have $\|y_j^2-y_j\|\to0$. Choose $N$ such that $\|y_j^2-y_j\|<1/4$ for every $j\geqslant N$, and let
\begin{equation}\label{eq:coordinate-projection-representatives}
p_j\colonequals
\begin{cases}
\kappa(y_j),&j\geqslant N,\\
0,&j<N.
\end{cases}
\end{equation}
For $j\geqslant N$, we have by \eqref{eq:projection-correction-bound}
\begin{equation}
\|p_j-y_j\|\leqslant2\|y_j^2-y_j\|\longrightarrow0.
\end{equation}
Thus $(p_j-y_j)_j\in\bigoplus_jM_{k_jm}(D)$, so the projection $(p_j)_j$ lifts $\bar p$. Identifying $K_0(M_{k_jm}(D))$ with $K_0(D)$, we obtain from \eqref{eq:coordinate-group-homomorphism} and \eqref{eq:coordinate-k-map}
\begin{equation}\label{eq:coordinate-projection-image}
\theta([p])=\bigl[([p_j])_j\bigr]\quad\text{in }\frac{\prod_jK_0(D)}{\bigoplus_jK_0(D)}.
\end{equation}

\begin{lemma}[{Dadarlat--Glebe \cite[Lemma 6.6]{DG2025}}]\label{lem:coefficient-injectivity}
Let $D$ be a separable unital nuclear $C^*$-algebra satisfying the UCT, let $k_j\geqslant1$ for $j\geqslant1$, and let
\begin{equation}\label{eq:injectivity-quotient-algebra}
B\colonequals \frac{\prod_jM_{k_j}(\mathbb C)}{\bigoplus_jM_{k_j}(\mathbb C)}.
\end{equation}
For $i=0,1$, the natural homomorphism
\begin{equation}\label{eq:coefficient-injectivity}
\theta\colon K_i(B\otimes D)\longrightarrow\frac{\prod_jK_i(D)}{\bigoplus_jK_i(D)}
\end{equation}
is injective.
\end{lemma}

Let $D=\mathbb C$, or let $D=\mathcal O_{s+1}$ for an integer $s\geqslant2$. In either case, $D$ is separable, unital, and nuclear, satisfies the UCT, and has $K_1(D)=0$ \cite[Definition 3.13 and the proof of Lemma 3.18]{Willett2026}. By Lemma \ref{lem:coefficient-injectivity}, there is an injective homomorphism
\begin{equation}\label{eq:section-3-display-38}
K_1(B\otimes D)\longrightarrow\frac{\prod_jK_1(D)}{\bigoplus_jK_1(D)}.
\end{equation}
Since $K_1(D)=0$, the group on the right is zero. Hence, for every integer $s\geqslant2$, we have
\begin{equation}\label{eq:quotient-k-one-vanishing}
K_1(B)=0, \qquad K_1(B\otimes\mathcal O_{s+1})=0.
\end{equation}

\begin{lemma}\label{lem:quotient-k-theory}\label{lem:corona-total-k}
Let $\Gamma$ be a countable discrete amenable group. Let $S_j$ be increasing finite subsets containing the identity, with $\bigcup_jS_j=\Gamma$, and let $(\delta_j)$ be a sequence of positive numbers with $\lim_{j\to\infty}\delta_j=0$. Suppose that $k_j\geqslant1$ and
\begin{equation}\label{eq:section-3-display-39}
\varphi_j,\psi_j\in\qrep(S_j,\delta_j;k_j), \qquad[\varphi_j]=[\psi_j]\quad\text{in }\QR(S_j,\delta_j).
\end{equation}
We extend $\varphi_j$ and $\psi_j$ by the identity outside $S_j^2$. Let
\begin{equation}\label{eq:section-3-display-40}
B\colonequals \frac{\prod_jM_{k_j}(\mathbb C)}{\bigoplus_jM_{k_j}(\mathbb C)}.
\end{equation}
These sequences define unital $*$-homomorphisms $\dot\varphi,\dot\psi\colon C^*(\Gamma)\to B$ by
\begin{equation}\label{eq:quotient-homomorphism-values}
\dot\varphi(g)\colonequals [(\varphi_j(g))_j], \qquad\dot\psi(g)\colonequals [(\psi_j(g))_j]
\end{equation}
for every $g\in\Gamma$.
Their induced homomorphisms satisfy
\begin{subequations}\label{eq:corona-k-equality}
\begin{equation}\label{eq:ordinary-k-equality}
\dot\varphi_*=\dot\psi_*\colon K_*(C^*(\Gamma))\longrightarrow K_*(B),
\end{equation}
and, for every integer $s\geqslant2$ and each $i\in\{0,1\}$,
\begin{equation}\label{eq:finite-coefficient-k-equality}
(\dot\varphi\otimes\operatorname{id}_{\mathcal O_{s+1}})_*=(\dot\psi\otimes\operatorname{id}_{\mathcal O_{s+1}})_*\colon K_i(C^*(\Gamma)\otimes\mathcal O_{s+1})\longrightarrow K_i(B\otimes\mathcal O_{s+1}).
\end{equation}
\end{subequations}
\end{lemma}

\begin{proof}
Let $D=\mathbb C$ or $D=\mathcal O_{s+1}$ for an integer $s\geqslant2$. In either case, $K_1(B\otimes D)=0$ by \eqref{eq:quotient-k-one-vanishing}, so it suffices to prove \eqref{eq:corona-k-equality} in degree zero. Let $\Phi_j,\Psi_j,R_j,L_j$ be the coordinate maps of the lifts in Section \ref{sec:quotient-lifts}. By \eqref{eq:lift-multiplicativity} and \eqref{eq:lift-endpoints}, they satisfy the hypotheses of Lemma \ref{lem:coefficient-projection-classes}.

Let $m\geqslant1$, and let $p$ be a projection in $M_m(C^*(\Gamma)\otimes D)$, which we identify with $C^*(\Gamma)\otimes M_m(D)$. For each $j$, let
\begin{equation}\label{eq:quotient-projection-lifts}
y_j\colonequals (\Phi_j\otimes\operatorname{id}_{M_m(D)})(p),\qquad z_j\colonequals (\Psi_j\otimes\operatorname{id}_{M_m(D)})(p).
\end{equation}
Since $0\leqslant p\leqslant1$ and both tensor maps are unital and positive by Lemma \ref{lem:tensor-product-estimates}, $y_j$ and $z_j$ are positive contractions in $M_{k_jm}(D)$.

Let $\lambda_m$ denote the $*$-homomorphism in \eqref{eq:coefficient-quotient-map} with coefficient algebra $M_m(D)$. For $a\in C^*(\Gamma)$ and $d\in M_m(D)$, we have $\dot\varphi(a)=[(\Phi_j(a))_j]$ by \eqref{eq:lift-classes}. Hence
\begin{equation}\label{eq:section-3-display-34}
\lambda_m\bigl(\dot\varphi(a)\otimes d\bigr)=[(\Phi_j(a)\otimes d)_j].
\end{equation}
The composition $\lambda_m\circ(\dot\varphi\otimes\operatorname{id}_{M_m(D)})$ is a $*$-homomorphism. By Lemma \ref{lem:tensor-product-estimates}, each map $\Phi_j\otimes\operatorname{id}_{M_m(D)}$ is contractive, so $x\mapsto [((\Phi_j\otimes\operatorname{id}_{M_m(D)})(x))_j]$ is a contractive linear map. By \eqref{eq:section-3-display-34}, these two maps have the same value on every elementary tensor. Since the linear span of the elementary tensors is dense in $C^*(\Gamma)\otimes M_m(D)$, the two maps have the same value at $p$. Applying this also to $\dot\psi$, we obtain
\begin{equation}\label{eq:section-3-display-35}
\begin{aligned}
\lambda_m\bigl((\dot\varphi\otimes\operatorname{id}_{M_m(D)})(p)\bigr)&=[(y_j)_j],\\
\lambda_m\bigl((\dot\psi\otimes\operatorname{id}_{M_m(D)})(p)\bigr)&=[(z_j)_j].
\end{aligned}
\end{equation}

By Lemma \ref{lem:coefficient-projection-classes}, for all sufficiently large $j$, the spectral projections $\kappa(y_j)$ and $\kappa(z_j)$ are defined and
\begin{equation}\label{eq:quotient-coordinate-projection-classes}
[\kappa(y_j)]=[\kappa(z_j)]\qquad\text{in }K_0(D).
\end{equation}
Using \eqref{eq:section-3-display-35} in the coordinate formula \eqref{eq:coordinate-projection-image}, we may represent $\theta((\dot\varphi\otimes\operatorname{id}_D)_*([p]))$ and $\theta((\dot\psi\otimes\operatorname{id}_D)_*([p]))$ by sequences with respective entries $[\kappa(y_j)]$ and $[\kappa(z_j)]$ for all sufficiently large $j$. By \eqref{eq:quotient-coordinate-projection-classes}, the difference of these sequences belongs to $\bigoplus_j K_0(D)$. Thus the two values of $\theta$ are equal. Since $\theta$ is injective by Lemma \ref{lem:coefficient-injectivity}, we have
\begin{equation}\label{eq:section-3-display-37}
(\dot\varphi\otimes\operatorname{id}_D)_*([p])=(\dot\psi\otimes\operatorname{id}_D)_*([p])\qquad\text{in }K_0(B\otimes D).
\end{equation}
Every element of $K_0(C^*(\Gamma)\otimes D)$ is a difference of classes of projections in matrix algebras over $C^*(\Gamma)\otimes D$. This proves \eqref{eq:corona-k-equality}.
\end{proof}

\section{A linear dimension bound}
\label{sec:compression}

We apply Dadarlat's theorem on approximate unitary equivalence. We then use projections of finite rank to prove the linear dimension bound in Proposition \ref{prop:linear-stabilization}.

\subsection{Approximate unitary equivalence}\label{subsec:approximate-unitary-equivalence}

For a Hilbert module $E$ over a $C^*$-algebra $D$, let $\mathcal K(E)$ denote the norm closure of the linear span of the rank-one operators $\theta_{\xi,\zeta}$ for $\xi,\zeta\in E$, defined by
\begin{equation}\label{eq:section-4-display-01}
\theta_{\xi,\zeta}(x)\colonequals \xi\langle\zeta,x\rangle
\end{equation}
for every $x\in E$.
In particular, $\mathcal K(\mathcal H\otimes D)\cong\mathcal K(\mathcal H)\otimes D$ for a Hilbert space $\mathcal H$.

\begin{thm}[{Dadarlat \cite[Theorem 5.1]{Dadarlat2000}}]\label{thm:dadarlat-stable-uniqueness}
Let $A$ be a separable unital nuclear $C^*$-algebra satisfying the UCT, and let $D$ be a unital $C^*$-algebra. Let $\sigma\colon A\to\mathcal B(\mathcal H)$ be a faithful unital quasidiagonal representation on a separable infinite-dimensional Hilbert space such that
\begin{equation}\label{eq:section-4-display-02}
\sigma(A)\cap\mathcal K(\mathcal H)=\{0\}.
\end{equation}
Let $\varphi,\psi\colon A\to D$ be unital $*$-homomorphisms. Suppose that, for $i=0,1$,
\begin{equation}\label{eq:section-4-display-03}
\varphi_*=\psi_*\colon K_i(A)\longrightarrow K_i(D),
\end{equation}
and, for every integer $s\geqslant2$ and $i=0,1$,
\begin{equation}\label{eq:dadarlat-finite-coefficient-equality}
(\varphi\otimes\operatorname{id}_{\mathcal O_{s+1}})_*=(\psi\otimes\operatorname{id}_{\mathcal O_{s+1}})_*\colon K_i(A\otimes\mathcal O_{s+1})\longrightarrow K_i(D\otimes\mathcal O_{s+1}).
\end{equation}
There are unitaries
\begin{equation}\label{eq:section-4-display-04}
v_n\in I+\mathcal K\bigl(D\oplus(\mathcal H\otimes D)\bigr)
\end{equation}
such that, for every $a\in A$,
\begin{equation}\label{eq:dadarlat-stable-comparison}
\|v_n(\varphi(a)\oplus(\sigma(a)\otimes1_D))v_n^*-(\psi(a)\oplus(\sigma(a)\otimes1_D))\|\longrightarrow0.
\end{equation}
\end{thm}

\begin{proof}
If $D=\{0\}$, take $v_n\colonequals I$ for every $n$. Assume $D\ne\{0\}$, and write $\gamma(a)\colonequals \sigma(a)\otimes1_D$. Since $A$ is nuclear, $\sigma$ is faithful and unital, and $\sigma(A)\cap\mathcal K(\mathcal H)=\{0\}$, the representation $\gamma$ is unitally absorbing by \cite[Example 3.3(a)]{Dadarlat2000}. Thus, for every unital representation $\rho$ of $A$ on a countably generated Hilbert module over $D$, the representations $\gamma\oplus\rho$ and $\gamma$ are approximately unitarily equivalent in the sense of \cite[Definitions 3.1 and 3.2]{Dadarlat2000}.

Since $\sigma$ is quasidiagonal, there is an increasing sequence $(p_i)$ of projections of finite rank on $\mathcal H$ such that $p_i\to I_{\mathcal H}$ strongly and $\|[p_i,\sigma(a)]\|\to0$ for every $a\in A$. For $\xi,\zeta\in\mathcal H$ and $d\in D$, we have by \eqref{eq:section-4-display-01}
\begin{equation}
(p_i\otimes1_D)(\theta_{\xi,\zeta}\otimes d)=\theta_{p_i\xi,\zeta}\otimes d\longrightarrow\theta_{\xi,\zeta}\otimes d\qquad\text{in norm}.
\end{equation}
The tensors $\theta_{\xi,\zeta}\otimes d$ have dense linear span in $\mathcal K(\mathcal H)\otimes D$. Since $\|p_i\otimes1_D\|\leqslant1$, it follows that $(p_i\otimes1_D)x\to x$ for every $x$ in this algebra. Taking adjoints gives $x(p_i\otimes1_D)\to x$. Thus the projections $p_i\otimes1_D$ form an approximate identity. For every $a\in A$, we also have
\begin{equation}\label{eq:dadarlat-quasidiagonal-commutators}
\bigl\|[p_i\otimes1_D,\gamma(a)]\bigr\|=\bigl\|[p_i,\sigma(a)]\otimes1_D\bigr\|=\bigl\|[p_i,\sigma(a)]\bigr\|\longrightarrow0.
\end{equation}
Hence $\gamma$ is quasidiagonal. Since $\gamma$ is also unitally absorbing, $A$ is quasidiagonal relative to $D$ \cite[Definition 3.5]{Dadarlat2000}.

By \eqref{eq:section-4-display-03} and \eqref{eq:dadarlat-finite-coefficient-equality}, $\varphi$ and $\psi$ satisfy condition $(3')$ in Dadarlat's introduction. Since $A$ satisfies the UCT, this condition is equivalent to condition (i) of \cite[Theorem 5.1]{Dadarlat2000}. Applying part (ii) with $\gamma$, we obtain unitaries $u_n=\lambda_n I+k_n$ such that
\begin{equation}
\bigl\|u_n\bigl(\varphi(a)\oplus\gamma(a)\bigr)u_n^*-\bigl(\psi(a)\oplus\gamma(a)\bigr)\bigr\|\longrightarrow0
\end{equation}
for every $a\in A$. Here $\lambda_n\in\mathbb C$, $k_n\in\mathcal K\bigl(D\oplus(\mathcal H\otimes D)\bigr)$, and $I$ is the identity on $D\oplus(\mathcal H\otimes D)$.

Expanding $u_n^*u_n=I$, we see that $(1-|\lambda_n|^2)I$ is compact. Since $D\ne\{0\}$ and $\mathcal H$ is infinite-dimensional, $I$ is not compact. Hence $|\lambda_n|=1$. Let $v_n\colonequals\overline{\lambda_n}u_n$. Then $v_n$ is unitary and $v_n-I=\overline{\lambda_n}k_n$ is compact. For every $a\in A$, we have
\begin{equation}
v_n\bigl(\varphi(a)\oplus\gamma(a)\bigr)v_n^*=u_n\bigl(\varphi(a)\oplus\gamma(a)\bigr)u_n^*.
\end{equation}
Thus the unitaries $v_n$ satisfy \eqref{eq:section-4-display-04} and \eqref{eq:dadarlat-stable-comparison}.
\end{proof}

\subsection{Finite rank compression}\label{subsec:finite-rank-compression}

To construct a finite-dimensional common summand, we use the polar decompositions of the operators $p_i\sigma(g)p_i$ on $p_i\mathcal H$.

\begin{lemma}\label{lem:finite-rank-compression}
Let $\Gamma$ be a countable discrete group, let $B$ be a unital $C^*$-algebra, and let $\dot\varphi,\dot\psi\colon C^*(\Gamma)\to B$ be unital $*$-homomorphisms. Let $\sigma\colon C^*(\Gamma)\to\mathcal B(\mathcal H)$ be a unital representation on a separable infinite-dimensional Hilbert space, with an increasing sequence $(p_i)$ of projections of finite rank such that $p_i\to I_{\mathcal H}$ strongly and
\begin{equation}\label{eq:section-4-display-05}
\|[p_i,\sigma(a)]\|\longrightarrow0
\end{equation}
for every $a\in C^*(\Gamma)$.
Let $F_0\subseteq\Gamma$ be a finite set containing the identity, and let $0<\varepsilon_0<1$. Let $v$ be a unitary with
\begin{equation}\label{eq:section-4-display-06}
v-I\in\mathcal K\bigl(B\oplus(\mathcal H\otimes B)\bigr).
\end{equation}
Suppose that
\begin{equation}\label{eq:fixed-unitary-comparison}
\max_{g\in F_0^2}\|v(\dot\varphi(g)\oplus(\sigma(g)\otimes1_B))v^*-(\dot\psi(g)\oplus(\sigma(g)\otimes1_B))\|<\frac{\varepsilon_0}{32}.
\end{equation}
Then there are an integer $a\geqslant1$, a quasi-representation $\pi\in\qrep(F_0,\varepsilon_0/16;a)$, and a unitary $u\in U(M_{a+1}(B))$ such that
\begin{equation}\label{eq:finite-rank-comparison}
\max_{g\in F_0^2}\|u(\dot\varphi(g)\oplus(\pi(g)\otimes1_B))u^*-(\dot\psi(g)\oplus(\pi(g)\otimes1_B))\|<\frac{\varepsilon_0}{16}.
\end{equation}
\end{lemma}

\begin{proof}
Let
\begin{equation}\label{eq:section-4-display-07}
P_i\colonequals I_B\oplus(p_i\otimes1_B), \qquad x_i\colonequals P_ivP_i+(I-P_i).
\end{equation}
Strong convergence of $p_i$ and density of the linear span of the elementary tensors give $\|P_i\xi-\xi\|\to0$ for every $\xi\in B\oplus(\mathcal H\otimes B)$. For rank-one operators, we have
\begin{equation}\label{eq:section-4-display-08}
P_i\theta_{\xi,\zeta}P_i=\theta_{P_i\xi,P_i\zeta}.
\end{equation}
Consequently,
\begin{equation}\label{eq:section-4-display-09}
\|P_i\theta_{\xi,\zeta}P_i-\theta_{\xi,\zeta}\|
\leqslant\|P_i\xi-\xi\|\,\|\zeta\|+\|\xi\|\,\|P_i\zeta-\zeta\|\longrightarrow0.
\end{equation}
Finite sums of rank-one operators are dense in the compact operators. Since $v-I$ is compact, it follows that
\begin{equation}\label{eq:compact-compression-limit}
\|x_i-v\|=\|P_i(v-I)P_i-(v-I)\|\longrightarrow0.
\end{equation}

For all sufficiently large $i$, we have $\|I-v^*x_i\|<1$, so $x_i$ is invertible. Moreover,
\begin{equation}\label{eq:section-4-display-10}
x_iP_i=P_ix_i=P_ivP_i, \qquad x_i(I-P_i)=I-P_i.
\end{equation}
Thus $P_ivP_i$ is invertible on the range of $P_i$. In the corner with identity $P_i$, define
\begin{equation}\label{eq:section-4-display-11}
u_i\colonequals P_ivP_i\bigl((P_ivP_i)^*(P_ivP_i)\bigr)^{-1/2}.
\end{equation}
Then $u_i^*u_i=u_iu_i^*=P_i$. By \eqref{eq:section-4-display-10} and \eqref{eq:section-4-display-11}, the polar unitary of $x_i$ equals $u_i$ on the range of $P_i$ and the identity on its orthogonal complement. Since $x_i^*x_i\to I$, we have $(x_i^*x_i)^{-1/2}\to I$ by continuous functional calculus \cite[Proposition 1.4.2 and Example 1.4.5]{WY2020}. Hence, using $x_i\to v$, we obtain
\begin{equation}\label{eq:corner-polar-convergence}
u_i+(I-P_i)=x_i(x_i^*x_i)^{-1/2}, \qquad\|u_i+(I-P_i)-v\|\longrightarrow0.
\end{equation}

For each $i$ with $p_i\ne0$ and each $g\in F_0^2$, let $b_i(g)$ be the operator on $p_i\mathcal H$ given by
\begin{equation}\label{eq:section-4-display-12}
b_i(g)\xi\colonequals p_i\sigma(g)\xi
\end{equation}
for every $\xi\in p_i\mathcal H$.
On the range of $P_i$, we have
\begin{equation}\label{eq:section-4-display-18}
P_i(\dot\varphi(g)\oplus(\sigma(g)\otimes1_B))P_i=\dot\varphi(g)\oplus(b_i(g)\otimes1_B).
\end{equation}
The same identity holds for $\dot\psi$.

For $g\in F_0^2$, we have
\begin{equation}\label{eq:compressed-unitary-defects}
\begin{aligned}
b_i(g)^*b_i(g)-I_{p_i\mathcal H}
&=-p_i\sigma(g)^*(I-p_i)\sigma(g)p_i|_{p_i\mathcal H},\\b_i(g)b_i(g)^*-I_{p_i\mathcal H}
&=-p_i\sigma(g)(I-p_i)\sigma(g)^*p_i|_{p_i\mathcal H}.
\end{aligned}
\end{equation}
Since
\begin{equation}
(I-p_i)\sigma(g)p_i=-[p_i,\sigma(g)]p_i, \qquad p_i\sigma(g)(I-p_i)=[p_i,\sigma(g)](I-p_i),
\end{equation}
we obtain
\begin{equation}\label{eq:section-4-display-14}
\begin{aligned}
&\max_{g\in F_0^2}\max\bigl\{\|b_i(g)^*b_i(g)-I_{p_i\mathcal H}\|,\|b_i(g)b_i(g)^*-I_{p_i\mathcal H}\|\bigr\}\\
&\qquad\leqslant\max_{g\in F_0^2}\|[p_i,\sigma(g)]\|^2\longrightarrow0.
\end{aligned}
\end{equation}
Thus, for all sufficiently large $i$, $b_i(g)$ is invertible for every $g\in F_0^2$. For such $i$ and each $g\in F_0^2$, let
\begin{equation}\label{eq:section-4-display-15}
\pi_i(g)\colonequals b_i(g)(b_i(g)^*b_i(g))^{-1/2}.
\end{equation}
By \cite[Lemma 2.7]{WWY92}, each $\pi_i(g)$ is unitary. Also $b_i(e)=\pi_i(e)=I_{p_i\mathcal H}$. Since $b_i(g)$ is a contraction, continuous functional calculus gives
\begin{equation}
\begin{aligned}
\|\pi_i(g)-b_i(g)\|
&=\|(b_i(g)^*b_i(g))^{1/2}-I_{p_i\mathcal H}\|\\
&\leqslant\|b_i(g)^*b_i(g)-I_{p_i\mathcal H}\|.
\end{aligned}
\end{equation}
Here we use $1-\sqrt t\leqslant1-t$ for $0\leqslant t\leqslant1$. It follows from \eqref{eq:section-4-display-14} that
\begin{equation}\label{eq:scalar-polar-error}
\max_{g\in F_0^2}\|\pi_i(g)-b_i(g)\|\longrightarrow0.
\end{equation}

For $g,h\in F_0$, we have
\begin{equation}\label{eq:section-4-display-16}
b_i(g)b_i(h)-b_i(gh)=-p_i\sigma(g)(I-p_i)\sigma(h)p_i|_{p_i\mathcal H}.
\end{equation}
Consequently, as in \cite[Lemma 8.10]{WWY92},
\begin{equation}\label{eq:scalar-compression-defect}
\max_{g,h\in F_0}\|b_i(g)b_i(h)-b_i(gh)\|\leqslant\max_{g\in F_0}\|[p_i,\sigma(g)]\|\longrightarrow0.
\end{equation}
Since $\|b_i(g)\|\leqslant1$ and $\|\pi_i(h)\|=1$, we obtain by the triangle inequality
\begin{equation}\label{eq:section-4-display-17}
\begin{aligned}
\|\pi_i(g)\pi_i(h)-\pi_i(gh)\|
&\leqslant\|\pi_i(g)-b_i(g)\|+\|\pi_i(h)-b_i(h)\|\\
&\quad+\|b_i(g)b_i(h)-b_i(gh)\|+\|b_i(gh)-\pi_i(gh)\|.
\end{aligned}
\end{equation}
Since $g,h,gh\in F_0^2$, \eqref{eq:scalar-polar-error} and \eqref{eq:scalar-compression-defect} imply
\begin{equation}\label{eq:polar-multiplicative-defect}
\max_{g,h\in F_0}\|\pi_i(g)\pi_i(h)-\pi_i(gh)\|\longrightarrow0.
\end{equation}

For a unitary $w$ and a contraction $T$, we have
\begin{equation}\label{eq:unitary-conjugation-estimate}
\begin{aligned}
wTw^*-vTv^*&=(w-v)Tw^*+vT(w^*-v^*),\\\|wTw^*-vTv^*\|
&\leqslant2\|w-v\|.
\end{aligned}
\end{equation}
For $g\in F_0^2$, we take $w\colonequals u_i+(I-P_i)$ and $T\colonequals \dot\varphi(g)\oplus(\sigma(g)\otimes1_B)$. Since $P_iw=wP_i=u_i$,
\begin{equation}
P_i(wTw^*)P_i=u_i(P_iTP_i)u_i^*.
\end{equation}
We multiply the difference in \eqref{eq:unitary-conjugation-estimate} on the left and right by $P_i$ and use \eqref{eq:section-4-display-18}. We then replace $b_i(g)$ by $\pi_i(g)$ in both direct sums. By the triangle inequality, we obtain
\begin{equation}\label{eq:compressed-comparison}
\begin{aligned}
&\max_{g\in F_0^2}\|u_i(\dot\varphi(g)\oplus(\pi_i(g)\otimes1_B))u_i^*-(\dot\psi(g)\oplus(\pi_i(g)\otimes1_B))\|\\
&\leqslant\max_{g\in F_0^2}\|v(\dot\varphi(g)\oplus(\sigma(g)\otimes1_B))v^*-(\dot\psi(g)\oplus(\sigma(g)\otimes1_B))\|\\
&\qquad+2\|u_i+(I-P_i)-v\|+2\max_{g\in F_0^2}\|\pi_i(g)-b_i(g)\|\\
&<\frac{\varepsilon_0}{32}+2\|u_i+(I-P_i)-v\|+2\max_{g\in F_0^2}\|\pi_i(g)-b_i(g)\|.
\end{aligned}
\end{equation}
The last inequality follows from \eqref{eq:fixed-unitary-comparison}.

By \eqref{eq:corner-polar-convergence}, \eqref{eq:scalar-polar-error}, and \eqref{eq:polar-multiplicative-defect}, we may choose $i$ sufficiently large, with $p_i\ne0$, such that
\begin{equation}\label{eq:compression-controls}
\begin{aligned}
2\|u_i+(I-P_i)-v\|+2\max_{g\in F_0^2}\|\pi_i(g)-b_i(g)\|
&<\frac{\varepsilon_0}{32},\\\max_{g,h\in F_0}\|\pi_i(g)\pi_i(h)-\pi_i(gh)\|
&<\frac{\varepsilon_0}{16}.
\end{aligned}
\end{equation}
Let $a\colonequals \operatorname{rank}p_i$ and identify $p_i\mathcal H$ unitarily with $\mathbb C^a$. Let $\pi\colonequals \pi_i$. Since $\pi(e)=I_a$, the second inequality in \eqref{eq:compression-controls} gives $\pi\in\qrep(F_0,\varepsilon_0/16;a)$.

With this identification, the range $B\oplus(p_i\mathcal H\otimes B)$ of $P_i$ is isomorphic to $B^{a+1}$. The adjointable operators on $B^{a+1}$ form $M_{a+1}(B)$. In this algebra, let $u\colonequals u_i$. By \eqref{eq:compressed-comparison} and the first inequality in \eqref{eq:compression-controls}, we obtain \eqref{eq:finite-rank-comparison}.
\end{proof}

\subsection{The linear dimension bound}\label{subsec:linear-dimension-bound}

We first construct a representation of $C^*(\Gamma)$ satisfying the hypotheses of Theorem \ref{thm:dadarlat-stable-uniqueness}.

\begin{lemma}\label{lem:quasidiagonal-representation}
Let $\Gamma$ be a countable discrete amenable group. Then $C^*(\Gamma)$ is separable, unital, and nuclear, and it satisfies the UCT. There exist a separable infinite-dimensional Hilbert space $\mathcal H$, a faithful unital representation
\begin{equation}\label{eq:section-4-display-22}
\sigma\colon C^*(\Gamma)\longrightarrow\mathcal B(\mathcal H),
\end{equation}
and an increasing sequence $(p_i)$ of projections of finite rank such that $p_i\to I_{\mathcal H}$ strongly and
\begin{equation}\label{eq:quasidiagonal-representation-projections}
\|[p_i,\sigma(a)]\|\longrightarrow0
\end{equation}
for every $a\in C^*(\Gamma)$.
The representation $\sigma$ also satisfies
\begin{equation}\label{eq:section-4-display-23}
\sigma(C^*(\Gamma))\cap\mathcal K(\mathcal H)=\{0\}.
\end{equation}
\end{lemma}

\begin{proof}
The canonical unitaries $g\in\Gamma$ generate $C^*(\Gamma)$, and $e$ is its unit. Since $\Gamma$ is countable, $C^*(\Gamma)$ is separable. By amenability, $C^*(\Gamma)$ is nuclear and the canonical quotient map $C^*(\Gamma)\to C_r^*(\Gamma)$ is an isomorphism \cite[II.10.2.6 and IV.3.5.2]{Blackadar2006}. By \cite[Lemma 3.5 and Proposition 10.7]{Tu1999}, $C^*(\Gamma)$ satisfies the UCT. By \cite[Corollary C]{TWW2017}, $C_r^*(\Gamma)$ is quasidiagonal. Thus $C^*(\Gamma)$ is quasidiagonal as well.

Choose a faithful unital quasidiagonal representation $\sigma_0\colon C^*(\Gamma)\to\mathcal B(\mathcal H_0)$ on a separable Hilbert space. By \cite[Proposition V.4.1.5]{Blackadar2006}, there is an increasing sequence $(q_i)$ of projections of finite rank on $\mathcal H_0$ such that
\begin{equation}\label{eq:initial-quasidiagonal-projections}
q_i\longrightarrow I_{\mathcal H_0}\quad\text{strongly}, \qquad \|[q_i,\sigma_0(a)]\|\longrightarrow0 \quad\text{for every }a\in C^*(\Gamma).
\end{equation}

Let $(e_n)_{n\geqslant1}$ be an orthonormal basis of $\ell^2(\mathbb N)$, and let $f_i$ be the orthogonal projection onto $\operatorname{span}\{e_1,\ldots,e_i\}$. Let
\begin{equation}\label{eq:quasidiagonal-amplification}
\mathcal H\colonequals \mathcal H_0\otimes\ell^2(\mathbb N),\qquad \sigma(a)\colonequals \sigma_0(a)\otimes I_{\ell^2(\mathbb N)},\qquad p_i\colonequals q_i\otimes f_i.
\end{equation}
Then $\mathcal H$ is separable and infinite-dimensional, and $\sigma$ is faithful and unital. The projections $p_i$ are increasing, and $\operatorname{rank}(p_i)=i\operatorname{rank}(q_i)$.

Let $\xi\in\mathcal H_0$ and $n\geqslant1$. For $i\geqslant n$, we have $f_i e_n=e_n$, so $p_i(\xi\otimes e_n)=q_i\xi\otimes e_n\to\xi\otimes e_n$. The linear span of the vectors $\xi\otimes e_n$ is dense in $\mathcal H$. Since $\|p_i\|\leqslant1$ for every $i$, it follows that $p_i\to I_{\mathcal H}$ strongly. For every $a\in C^*(\Gamma)$, we have $[p_i,\sigma(a)]=[q_i,\sigma_0(a)]\otimes f_i$. Since $\|f_i\|=1$, we obtain from \eqref{eq:initial-quasidiagonal-projections}
\begin{equation}\label{eq:amplified-quasidiagonal-projections}
\|[p_i,\sigma(a)]\|=\|[q_i,\sigma_0(a)]\|\longrightarrow0.
\end{equation}

Let $a$ be a nonzero element of $C^*(\Gamma)$. Since $\sigma_0$ is faithful, there is a unit vector $\xi\in\mathcal H_0$ such that $\sigma_0(a)\xi\ne0$. For every $n\geqslant1$, we have $\sigma(a)(\xi\otimes e_n)=\sigma_0(a)\xi\otimes e_n$. Hence, for $m\ne n$,
\begin{equation}\label{eq:amplified-noncompactness}
\begin{aligned}
\bigl\|\sigma(a)(\xi\otimes e_n)-\sigma(a)(\xi\otimes e_m)\bigr\|
&=\|\sigma_0(a)\xi\|\,\|e_n-e_m\|\\
&=\sqrt{2}\,\|\sigma_0(a)\xi\|>0.
\end{aligned}
\end{equation}
Thus $(\sigma(a)(\xi\otimes e_n))_{n\geqslant1}$ has no subsequence that converges in norm. Since $\|\xi\otimes e_n\|=1$ for every $n$, $\sigma(a)$ is not compact. This holds for every $a\ne0$, so $\sigma(C^*(\Gamma))\cap\mathcal K(\mathcal H)=\{0\}$.
\end{proof}

\begin{prop}\label{prop:linear-stabilization}
Let $\Gamma$ be a countable discrete amenable group. Let $F_0\subseteq\Gamma$ be a finite set containing the identity, and let $0<\varepsilon_0<1$. There exist a finite subset $S_c\supseteq F_0^2$, a number $0<\delta_c<\varepsilon_0/16$, and an integer $C_0\geqslant1$ with the following property.

For every $k\geqslant1$ and every $\varphi,\psi\in\qrep(S_c,\delta_c;k)$ satisfying $[\varphi]=[\psi]$ in $\QR(S_c,\delta_c)$, there are an integer $0\leqslant\ell\leqslant C_0k$, a quasi-representation $r\in\qrep(F_0,\varepsilon_0/16;\ell)$, and a unitary $V\in U(k+\ell)$ such that
\begin{equation}\label{eq:section-4-display-19}
\max_{g\in F_0^2}\|V(\varphi(g)\oplus r(g))V^*-(\psi(g)\oplus r(g))\|<\frac{\varepsilon_0}{8}.
\end{equation}
The set $S_c$ and the constants $\delta_c,C_0$ depend only on $\Gamma,F_0,\varepsilon_0$.
\end{prop}

\begin{proof}
Suppose, for a contradiction, that no such $S_c,\delta_c,C_0$ exist. Choose increasing finite subsets $S_j\subseteq\Gamma$ and numbers $\delta_j$ such that
\begin{equation}\label{eq:section-4-display-20}
F_0^2\subseteq S_j,\qquad\bigcup_{j=1}^{\infty}S_j=\Gamma,\qquad 0<\delta_j<\frac{\varepsilon_0}{16},\qquad\delta_j\searrow0.
\end{equation}
For each $j\geqslant1$, apply this assumption with $S_c=S_j$, $\delta_c=\delta_j$, and $C_0=j$. We obtain an integer $k_j\geqslant1$ and maps $\varphi_j,\psi_j\in\qrep(S_j,\delta_j;k_j)$ satisfying $[\varphi_j]=[\psi_j]$ in $\QR(S_j,\delta_j)$. For every integer $0\leqslant\ell\leqslant jk_j$, every $r\in\qrep(F_0,\varepsilon_0/16;\ell)$, and every $V\in U(k_j+\ell)$, these maps satisfy
\begin{equation}\label{eq:contradiction-bound}
\max_{g\in F_0^2}\|V(\varphi_j(g)\oplus r(g))V^*-(\psi_j(g)\oplus r(g))\|\geqslant\frac{\varepsilon_0}{8}.
\end{equation}

Extend $\varphi_j$ and $\psi_j$ by the identity outside $S_j^2$, and let
\begin{equation}\label{eq:section-4-display-21}
B\colonequals \frac{\prod_jM_{k_j}(\mathbb C)}{\bigoplus_jM_{k_j}(\mathbb C)}.
\end{equation}
By Lemma \ref{lem:quotient-k-theory}, these sequences define unital $*$-homomorphisms $\dot\varphi,\dot\psi\colon C^*(\Gamma)\to B$ satisfying \eqref{eq:corona-k-equality}. Choose $\sigma$ and $(p_i)$ as in Lemma \ref{lem:quasidiagonal-representation}.

Apply Theorem \ref{thm:dadarlat-stable-uniqueness} with $A=C^*(\Gamma)$ and $D=B$. Since $F_0^2$ is finite, we may choose $n$ such that $v\colonequals v_n$ satisfies \eqref{eq:fixed-unitary-comparison}. By \eqref{eq:section-4-display-04}, we have
\begin{equation}\label{eq:section-4-display-24}
v\in I+\mathcal K\bigl(B\oplus(\mathcal H\otimes B)\bigr).
\end{equation}

By Lemma \ref{lem:finite-rank-compression}, there are $a\geqslant1$, $\pi\in\qrep(F_0,\varepsilon_0/16;a)$, and $u\in U(M_{a+1}(B))$ satisfying \eqref{eq:finite-rank-comparison}. The integer $a$ and the map $\pi$ are independent of the coordinate index $j$.

By choosing a representative sequence for each matrix entry and grouping the entries by coordinate, we obtain the isomorphism
\begin{equation}\label{eq:section-4-display-25}
M_{a+1}(B)\cong\frac{\prod_jM_{(a+1)k_j}(\mathbb C)}{\bigoplus_jM_{(a+1)k_j}(\mathbb C)}.
\end{equation}
Choose a bounded sequence $(x_j)_j$ with $x_j\in M_{(a+1)k_j}(\mathbb C)$ and $u=[(x_j)_j]$. Since $u$ is unitary,
\begin{equation}\label{eq:section-4-display-26}
\|x_j^*x_j-I\|\longrightarrow0.
\end{equation}
For all sufficiently large $j$, we have $\|x_j^*x_j-I\|<1$, so $x_j^*x_j$ is invertible. Since $x_j$ is a square matrix, $x_j$ is invertible as well. For these indices, let
\begin{equation}\label{eq:section-4-display-27}
u_j\colonequals x_j(x_j^*x_j)^{-1/2}\in U((a+1)k_j).
\end{equation}
Since $x_j=u_j(x_j^*x_j)^{1/2}$, continuous functional calculus gives
\begin{equation}\label{eq:section-4-display-28}
\begin{aligned}
\|u_j-x_j\|
&=\|(x_j^*x_j)^{1/2}-I\|\\
&\leqslant\|x_j^*x_j-I\|\longrightarrow0.
\end{aligned}
\end{equation}
Here we use $|\sqrt t-1|\leqslant|t-1|$ for $t\geqslant0$. Let $u_j\colonequals I_{(a+1)k_j}$ at the remaining finitely many indices. Then
\begin{equation}\label{eq:coordinate-unitary-lifts}
(u_j-x_j)_j\in\bigoplus_jM_{(a+1)k_j}(\mathbb C), \qquad[(u_j)_j]=[(x_j)_j]=u.
\end{equation}

For each $g\in F_0^2$, let $r_j(g)\colonequals \pi(g)\otimes I_{k_j}$. Each $r_j(g)$ is unitary, and $r_j(e)=I_{ak_j}$. Since $\pi\in\qrep(F_0,\varepsilon_0/16;a)$, for all $g,h\in F_0$ we have
\begin{equation}\label{eq:section-4-display-30}
\|r_j(g)r_j(h)-r_j(gh)\|=\|\pi(g)\pi(h)-\pi(gh)\|<\frac{\varepsilon_0}{16}.
\end{equation}
Thus $r_j\in\qrep(F_0,\varepsilon_0/16;ak_j)$.

Under \eqref{eq:section-4-display-25}, for every $g\in F_0^2$ we have
\begin{equation}
\dot\varphi(g)\oplus(\pi(g)\otimes1_B)=\left[(\varphi_j(g)\oplus r_j(g))_j\right],
\end{equation}
and the same identity holds for $\dot\psi$ and $\psi_j$. By \eqref{eq:coordinate-unitary-lifts}, the quotient norm formula \eqref{eq:quotient-norm}, and finiteness of $F_0^2$, we obtain
\begin{equation}\label{eq:coordinate-comparison-limit}
\begin{aligned}
&\limsup_{j\to\infty}\max_{g\in F_0^2}\|u_j(\varphi_j(g)\oplus r_j(g))u_j^*-(\psi_j(g)\oplus r_j(g))\|\\
&\quad=\max_{g\in F_0^2}\|u(\dot\varphi(g)\oplus(\pi(g)\otimes1_B))u^*-(\dot\psi(g)\oplus(\pi(g)\otimes1_B))\|<\frac{\varepsilon_0}{16},
\end{aligned}
\end{equation}
where the last inequality is \eqref{eq:finite-rank-comparison}. For all sufficiently large $j$, we have
\begin{equation}\label{eq:coordinate-comparison}
\max_{g\in F_0^2}\|u_j(\varphi_j(g)\oplus r_j(g))u_j^*-(\psi_j(g)\oplus r_j(g))\|<\frac{\varepsilon_0}{8}.
\end{equation}
Choose such a $j$ with $j\geqslant a$. Then $\dim r_j=ak_j\leqslant jk_j$. By \eqref{eq:contradiction-bound} with $\ell=ak_j$, $r=r_j$, and $V=u_j$, the same maximum is at least $\varepsilon_0/8$, a contradiction.
\end{proof}

\section{Dimension bounds}
\label{sec:main}

We prove the bound $\ell\leqslant Ck/\eta$ by subdividing a homotopy with Lipschitz constant at most $\pi$. We then obtain the same bound for quasi-representations with equal characters. Finally, we prove that the order $k/\eta$ is optimal whenever $F_0\ne\{e\}$.

\subsection{The upper bound}\label{subsec:quantitative-dimension-bound}

\begin{thm}\label{thm:quantitative-stable-equivalence}
Let $\Gamma$ be a countable discrete amenable group. Let $F_0\subseteq\Gamma$ be a finite set containing the identity, and let $0<\varepsilon_0<1$. There exist a finite subset $F_1\supseteq F_0^2$, a number $0<\varepsilon_1\leqslant\varepsilon_0/2$, and a constant $C>0$ with the following property.

Let $k\geqslant1$ be an integer, and let $\varphi,\psi\in\qrep(F_1,\varepsilon_1;k)$ satisfy $[\varphi]=[\psi]$ in $\QR(F_1,\varepsilon_1)$. For every $0<\eta\leqslant1$, there exist an integer $\ell\geqslant0$, a quasi-representation $q'\in\qrep(F_0,\varepsilon_0/2;\ell)$, and a unitary $u\in U(k+\ell)$ such that
\begin{equation}\label{eq:section-5-display-01}
\ell\leqslant C\frac{k}{\eta}
\end{equation}
and
\begin{equation}\label{eq:section-5-display-02}
\left\|u\bigl(\varphi(g)\oplus q'(g)\bigr)u^*-\bigl(\psi(g)\oplus q'(g)\bigr)\right\|<\eta
\end{equation}
for every $g\in F_0^2$.
\end{thm}

\begin{proof}
Choose $S_c,\delta_c,C_0$ as in Proposition \ref{prop:linear-stabilization} for the given $F_0,\varepsilon_0$. Let
\begin{equation}\label{eq:main-controls}
F_1\colonequals S_c,\qquad \varepsilon_1\colonequals \delta_c,\qquad C\colonequals (C_0+1)(1+\pi).
\end{equation}
These choices depend only on $\Gamma,F_0,\varepsilon_0$, and $\varepsilon_1<\varepsilon_0/16\leqslant\varepsilon_0/2$.

Let $\varphi,\psi$ satisfy the hypotheses of the theorem. By Proposition \ref{prop:linear-stabilization}, there exist a common summand
\begin{equation}\label{eq:initial-summand}
\tau\in\qrep(F_0,\varepsilon_0/16;\ell_0), \qquad 0\leqslant\ell_0\leqslant C_0k,
\end{equation}
and a unitary $V_0\in U(k+\ell_0)$ such that
\begin{equation}\label{eq:coarse-comparison}
\max_{g\in F_0^2}\|V_0(\varphi(g)\oplus\tau(g))V_0^*-(\psi(g)\oplus\tau(g))\|<\frac{\varepsilon_0}{8}.
\end{equation}
Let $N\colonequals k+\ell_0$. By \eqref{eq:initial-summand},
\begin{equation}\label{eq:comparison-dimension}
N\leqslant(C_0+1)k.
\end{equation}

\phantomsection\label{sec:stable}
The restrictions of $\varphi,\psi$ to $F_0^2$ belong to $\qrep(F_0,\varepsilon_0/16;k)$. We use the same notation for these restrictions. Apply Lemma \ref{lem:principal-logarithm} to $V_0(\varphi\oplus\tau)V_0^*$ and $\psi\oplus\tau$, with $\delta=\varepsilon_0/16$ and $\rho=\varepsilon_0/8$. We obtain a unital homotopy $\widetilde H$ with endpoints
\begin{equation}\label{eq:logarithm-path-endpoints}
\widetilde H(0)=V_0(\varphi\oplus\tau)V_0^*, \qquad\widetilde H(1)=\psi\oplus\tau.
\end{equation}
For $g,h\in F_0$ and $t\in[0,1]$,
\begin{equation}\label{eq:homotopy-defect}
\|\widetilde H(t)(g)\widetilde H(t)(h)-\widetilde H(t)(gh)\|<\frac{\varepsilon_0}{16}+3\frac{\varepsilon_0}{8}=\frac{7\varepsilon_0}{16}<\frac{\varepsilon_0}{2}.
\end{equation}
Thus $\widetilde H$ is a path in $\qrep(F_0,\varepsilon_0/2;N)$. By \eqref{eq:logarithm-path-lipschitz}, for all $s,t\in[0,1]$ we have
\begin{equation}\label{eq:homotopy-lipschitz}
\max_{g\in F_0^2}\|\widetilde H(t)(g)-\widetilde H(s)(g)\|\leqslant\pi|t-s|.
\end{equation}

For $0<\eta\leqslant1$, let
\begin{equation}\label{eq:subdivision-count}
m\colonequals 1+\left\lfloor\frac{\pi}{\eta}\right\rfloor.
\end{equation}
For every integer $0\leqslant j<m$, we use \eqref{eq:homotopy-lipschitz} and $m>\pi/\eta$ to obtain
\begin{equation}\label{eq:sample-increment}
\max_{g\in F_0^2}\left\|\widetilde H\left(\frac{j+1}{m}\right)(g)-\widetilde H\left(\frac jm\right)(g)\right\|\leqslant\frac\pi m<\eta.
\end{equation}
For $g\in F_0^2$, let
\begin{equation}\label{eq:sampled-summand}
q'(g)\colonequals \tau(g)\oplus\bigoplus_{j=1}^{m-1}\widetilde H\left(\frac jm\right)(g).
\end{equation}
By Lemma \ref{lem:homotopy-subdivision}, we have
\begin{equation}\label{eq:added-dimension}
q'\in\qrep(F_0,\varepsilon_0/2;\ell), \qquad\ell=\ell_0+(m-1)N=mN-k.
\end{equation}
There is also a unitary $u\in U(k+\ell)$ satisfying \eqref{eq:section-5-display-02}. By \eqref{eq:comparison-dimension}, \eqref{eq:subdivision-count}, and $0<\eta\leqslant1$,
\begin{equation}\label{eq:dimension-bound}
\begin{aligned}
\ell=mN-k
&\leqslant m(C_0+1)k\\
&\leqslant(C_0+1)k\left(1+\frac{\pi}{\eta}\right)\\
&\leqslant(C_0+1)(1+\pi)\frac{k}{\eta}=C\frac{k}{\eta}.
\end{aligned}
\end{equation}
\end{proof}

\subsection{Quasi-representations with equal characters}\label{subsec:equal-characters}

\begin{coro}\label{cor:character-dimension}
Let $\Gamma$ be a countable discrete amenable group. Let $F_0\subseteq\Gamma$ be a finite set containing the identity, and let $0<\varepsilon_0<1$. There exist $C>0$ and $d_0>0$ such that, for every $d\geqslant d_0$, there are a finite set $F_d$ and a number $\varepsilon_d$ satisfying
\begin{equation}\label{eq:character-source-controls}
F_d\supseteq F_0^2\cup B(e,4d), \qquad 0<\varepsilon_d<\varepsilon_0/4,
\end{equation}
with the following property. If $k\geqslant1$ is an integer and $\varphi,\psi\in\qrep(F_d,\varepsilon_d;k)$ satisfy
\begin{equation}\label{eq:character-equality}
\chi_d([\varphi])=\chi_d([\psi]) \quad\text{in }K^0_\Gamma(P_d(\Gamma)),
\end{equation}
then, for every $0<\eta\leqslant1$, there exist an integer $\ell\geqslant0$, a quasi-representation $q'\in\qrep(F_0,\varepsilon_0/2;\ell)$, and a unitary $u\in U(k+\ell)$ such that $\ell\leqslant Ck/\eta$ and
\begin{equation}\label{eq:character-dimension-comparison}
\max_{g\in F_0^2}\left\|u\bigl(\varphi(g)\oplus q'(g)\bigr)u^*-\bigl(\psi(g)\oplus q'(g)\bigr)\right\|<\eta.
\end{equation}
\end{coro}

\begin{proof}
Given $F_0$ and $\varepsilon_0$, choose $F_1$, $\varepsilon_1$, and $C$ as in Theorem \ref{thm:quantitative-stable-equivalence}. Let $d_0>0$ be as in \cite[Theorem 1.2(i)]{WWY92} for the pair $(F_1,\varepsilon_1/2)$. Let $d\geqslant d_0$. We may choose a finite set $F_d\supseteq F_1\cup B(e,4d)$ and $0<\delta\leqslant\varepsilon_1/2$. Let $\varepsilon_d\colonequals\delta/2$. Since $F_1\supseteq F_0^2$ and $0<\varepsilon_d\leqslant\varepsilon_1/4<\varepsilon_0/4$, we obtain \eqref{eq:character-source-controls}.

Suppose that $\varphi,\psi\in\qrep(F_d,\varepsilon_d;k)$ satisfy \eqref{eq:character-equality}. Since $\varepsilon_d\leqslant\delta$, these maps are $(F_d,\delta)$-quasi-representations. Then $\varphi|_{F_1^2}$ and $\psi|_{F_1^2}$ represent the same class in the group $\mathrm{QR}(F_1,\varepsilon_1/2)$. By \cite[Remark 3.10]{WWY92}, there exist an integer $m\geqslant0$, a map $\tau\colon F_1^2\to U(m)$, and a continuous path $H\colon[0,1]\to U(k+m)^{F_1^2}$ with endpoints
\begin{equation}\label{eq:character-homotopy-endpoints}
H(0)=\varphi|_{F_1^2}\oplus\tau, \qquad H(1)=\psi|_{F_1^2}\oplus\tau.
\end{equation}
For every $t\in[0,1]$, we have
\begin{equation}\label{eq:character-homotopy-defect}
\max_{g,h\in F_1}\|H(t)(g)H(t)(h)-H(t)(gh)\|<\varepsilon_1/2.
\end{equation}
Taking $g=h=e$ in \eqref{eq:character-homotopy-defect} and using unitarity, we obtain
\begin{equation}\label{eq:character-identity-estimate}
\|H(t)(e)-I_{k+m}\|=\|H(t)(e)^2-H(t)(e)\|<\varepsilon_1/2.
\end{equation}
For each $t\in[0,1]$ and each $g\in F_1^2$, we define
\begin{equation}\label{eq:character-homotopy-normalization}
\widehat H(t)(g)\colonequals H(t)(e)^*H(t)(g).
\end{equation}
The map $t\mapsto\widehat H(t)$ is continuous, and each $\widehat H(t)$ is unital and takes values in $U(k+m)$. For every $g,h\in F_1$ and $t\in[0,1]$, we obtain from \eqref{eq:character-homotopy-defect} and \eqref{eq:character-identity-estimate}
\begin{equation}\label{eq:normalized-homotopy-defect}
\begin{aligned}
&\|\widehat H(t)(g)\widehat H(t)(h)-\widehat H(t)(gh)\|\\
&\quad=\|H(t)(g)H(t)(e)^*H(t)(h)-H(t)(gh)\|\\
&\quad\leqslant\|H(t)(g)H(t)(h)-H(t)(gh)\|+\|H(t)(g)(H(t)(e)^*-I_{k+m})H(t)(h)\|\\
&\quad=\|H(t)(g)H(t)(h)-H(t)(gh)\|+\|H(t)(e)^*-I_{k+m}\|<\varepsilon_1.
\end{aligned}
\end{equation}
Thus $\widehat H$ is a homotopy in $\qrep(F_1,\varepsilon_1;k+m)$. For $g\in F_1^2$, let $r(g)\colonequals\tau(e)^*\tau(g)$. Since $\varphi(e)=\psi(e)=I_k$, we obtain
\begin{equation}\label{eq:normalized-homotopy-endpoints}
\widehat H(0)=\varphi|_{F_1^2}\oplus r,\qquad
\widehat H(1)=\psi|_{F_1^2}\oplus r.
\end{equation}
We have $r(e)=I_m$. For $g,h\in F_1$, the matrix $r(g)r(h)-r(gh)$ is the second diagonal block of $\widehat H(0)(g)\widehat H(0)(h)-\widehat H(0)(gh)$ by \eqref{eq:normalized-homotopy-endpoints}. The norm of this block is at most the norm of the full matrix, which is less than $\varepsilon_1$ by \eqref{eq:normalized-homotopy-defect}, so $r\in\qrep(F_1,\varepsilon_1;m)$. By \eqref{eq:stable-class-homotopy} and \eqref{eq:normalized-homotopy-endpoints}, we obtain
\begin{equation}\label{eq:character-stable-class}
[\varphi|_{F_1^2}]=[\psi|_{F_1^2}] \quad\text{in }\QR(F_1,\varepsilon_1).
\end{equation}
Applying Theorem \ref{thm:quantitative-stable-equivalence} to $\varphi|_{F_1^2}$ and $\psi|_{F_1^2}$ gives $\ell\leqslant Ck/\eta$ and \eqref{eq:character-dimension-comparison} on $F_0^2$.
\end{proof}

\subsection{Optimality}\label{subsec:optimality}

If $F_0=\{e\}$, then $F_0^2=\{e\}$. Since every $k$-dimensional unital quasi-representation sends $e$ to $I_k$, we may take $\ell=0$.

\begin{lemma}\label{lem:common-summand-trace}
Let $k\geqslant1$ and $\ell\geqslant0$ be integers. Let $x,y\in M_k(\mathbb C)$, $z\in M_\ell(\mathbb C)$, and $u\in U(k+\ell)$. Write $\operatorname{Tr}$ for the unnormalized matrix trace. Then
\begin{equation}\label{eq:trace-dimension-estimate}
|\operatorname{Tr}(x)-\operatorname{Tr}(y)|\leqslant(k+\ell)\|u(x\oplus z)u^*-(y\oplus z)\|.
\end{equation}
In particular, if $\eta>0$ and $\|u(x\oplus z)u^*-(y\oplus z)\|<\eta$, then
\begin{equation}\label{eq:common-summand-trace-bound}
\ell>\frac{|\operatorname{Tr}(x)-\operatorname{Tr}(y)|}{\eta}-k.
\end{equation}
\end{lemma}

\begin{proof}
By unitary invariance and additivity of the trace, we have
\begin{equation}\label{eq:trace-computation}
\begin{aligned}
\operatorname{Tr}\bigl(u(x\oplus z)u^*-(y\oplus z)\bigr)
&=\operatorname{Tr}(x)+\operatorname{Tr}(z)-\operatorname{Tr}(y)-\operatorname{Tr}(z)\\
&=\operatorname{Tr}(x)-\operatorname{Tr}(y).
\end{aligned}
\end{equation}
For every $X\in M_{k+\ell}(\mathbb C)$, we have $|\operatorname{Tr}(X)|\leqslant(k+\ell)\|X\|$. Apply this inequality to $X=u(x\oplus z)u^*-(y\oplus z)$ to obtain \eqref{eq:trace-dimension-estimate}. If $\|X\|<\eta$, then
\begin{equation}\label{eq:trace-obstruction}
|\operatorname{Tr}(x)-\operatorname{Tr}(y)|<(k+\ell)\eta.
\end{equation}
Dividing \eqref{eq:trace-obstruction} by $\eta$ and subtracting $k$, we obtain \eqref{eq:common-summand-trace-bound}.
\end{proof}

\begin{thm}\label{thm:optimal-order}
Let $\Gamma$ be a countable discrete group. Let $F_0,F_1\subseteq\Gamma$ be finite sets such that $e\in F_0$, $F_0\ne\{e\}$, and $F_1\supseteq F_0^2$. Let $0<\varepsilon_1<1/2$. For every integer $k\geqslant1$, there exist homotopic quasi-representations $\varphi,\psi\in\qrep(F_1,\varepsilon_1;k)$ with the following property.

Let $0<\eta\leqslant1$. Suppose that an integer $\ell\geqslant0$, a map $q'\colon F_0^2\to U(\ell)$, and a unitary $u\in U(k+\ell)$ satisfy
\begin{equation}\label{eq:optimal-order-comparison}
\max_{g\in F_0^2}\left\|u\bigl(\varphi(g)\oplus q'(g)\bigr)u^*-\bigl(\psi(g)\oplus q'(g)\bigr)\right\|<\eta.
\end{equation}
Then the dimension of the common summand satisfies
\begin{equation}\label{eq:optimal-order-general-dimension}
\ell>\frac{2\sin(\varepsilon_1/8)}{\eta}\,k-k.
\end{equation}
If, in addition, $0<\eta\leqslant\sin(\varepsilon_1/8)$, then
\begin{equation}\label{eq:optimal-order-general-bound}
\ell>\sin(\varepsilon_1/8)\frac{k}{\eta}.
\end{equation}
\end{thm}

\begin{proof}
Let $k\geqslant1$. For $0\leqslant t\leqslant1$ and $g\in F_1^2$, define
\begin{equation}\label{eq:optimal-order-homotopy}
H(t)(g)\colonequals
\begin{cases}
I_k,&g=e,\\
e^{it\varepsilon_1/4}I_k,&g\ne e
\end{cases}.
\end{equation}
Each map $H(t)$ is unital and takes values in $U(k)$. For $g,h\in F_1$, we have
\begin{equation}\label{eq:optimal-order-homotopy-products}
\|H(t)(g)H(t)(h)-H(t)(gh)\|=
\begin{cases}
0,&g=e\text{ or }h=e,\\
|e^{it\varepsilon_1/2}-1|,&g,h\ne e,\ gh=e,\\
|e^{it\varepsilon_1/4}-1|,&g,h,gh\ne e.
\end{cases}
\end{equation}
Using $|e^{ir}-1|\leqslant|r|$ for $r\in\mathbb R$, we obtain
\begin{equation}\label{eq:optimal-order-homotopy-estimate}
\|H(t)(g)H(t)(h)-H(t)(gh)\|\leqslant\frac{t\varepsilon_1}{2}\leqslant\frac{\varepsilon_1}{2}<\varepsilon_1.
\end{equation}
Thus $H(t)\in\qrep(F_1,\varepsilon_1;k)$ for every $t\in[0,1]$. By \eqref{eq:optimal-order-homotopy}, $t\mapsto H(t)(g)$ is norm continuous for each $g\in F_1^2$, so $H$ is a homotopy. Let $\varphi\colonequals H(0)$ and $\psi\colonequals H(1)$.

Choose $a\in F_0\setminus\{e\}$. At this element,
\begin{equation}\label{eq:optimal-order-trace-difference}
\left|\operatorname{Tr}(\varphi(a))-\operatorname{Tr}(\psi(a))\right|=k\left|1-e^{i\varepsilon_1/4}\right|=2k\sin(\varepsilon_1/8).
\end{equation}
Suppose that $\ell,q',u$ satisfy \eqref{eq:optimal-order-comparison}. Apply Lemma \ref{lem:common-summand-trace} with $x=\varphi(a)$, $y=\psi(a)$, and $z=q'(a)$. By \eqref{eq:optimal-order-trace-difference}, we obtain \eqref{eq:optimal-order-general-dimension}.

For $0<\eta\leqslant\sin(\varepsilon_1/8)$,
\begin{equation}\label{eq:optimal-order-small-eta}
\begin{aligned}
\frac{2\sin(\varepsilon_1/8)}{\eta}\,k-k
&=\frac{\sin(\varepsilon_1/8)}{\eta}\,k+\left(\frac{\sin(\varepsilon_1/8)}{\eta}-1\right)k\\
&\geqslant\frac{\sin(\varepsilon_1/8)}{\eta}\,k.
\end{aligned}
\end{equation}
Combining \eqref{eq:optimal-order-general-dimension} and \eqref{eq:optimal-order-small-eta} proves \eqref{eq:optimal-order-general-bound}.
\end{proof}

The endpoints $\varphi,\psi$ are homotopic, so $[\varphi]=[\psi]$ in $\QR(F_1,\varepsilon_1)$. For each $k$, this pair is independent of $\eta$. With $F_1,\varepsilon_1$ fixed as in Theorem \ref{thm:quantitative-stable-equivalence}, the coefficient $\sin(\varepsilon_1/8)$ is positive and independent of $k,\eta$. Thus, when $F_0\ne\{e\}$, the order $k/\eta$ in Theorem \ref{thm:quantitative-stable-equivalence} is optimal.

For the character estimate, suppose that $F_0\ne\{e\}$ and fix $d\geqslant d_0$ and the parameters $F_d,\varepsilon_d$ in Corollary \ref{cor:character-dimension}. For each $k\geqslant1$, apply Theorem \ref{thm:optimal-order} with $F_1=F_d$ and $\varepsilon_1=\varepsilon_d$ to obtain homotopic quasi-representations $\varphi,\psi\in\qrep(F_d,\varepsilon_d;k)$. Their characters at scale $d$ are equal by homotopy invariance \cite[Proposition 4.8]{WWY92}.

Let $0<\eta\leqslant\sin(\varepsilon_d/8)$. If an integer $\ell\geqslant0$, a map $q'\colon F_0^2\to U(\ell)$, and a unitary $u\in U(k+\ell)$ satisfy \eqref{eq:character-dimension-comparison}, then by \eqref{eq:optimal-order-general-bound},
\begin{equation}\label{eq:character-optimal-dimension}
\ell>\sin(\varepsilon_d/8)\frac{k}{\eta}.
\end{equation}
Thus the order $k/\eta$ in Corollary \ref{cor:character-dimension} is also optimal for each fixed choice of $d,F_d,\varepsilon_d$.

\begin{eg}\label{ex:optimal-order-z}
Let $\Gamma=\langle a\rangle\cong\mathbb Z$ and $F_0\colonequals \{e,a\}$. For each integer $k\geqslant1$, let $\varphi,\psi\colon\Gamma\to U(k)$ be the unitary representations given by
\begin{equation}\label{eq:optimal-order-representations}
\varphi(a^n)\colonequals I_k,\qquad \psi(a^n)\colonequals (-1)^n I_k
\end{equation}
for every $n\in\mathbb Z$. For each $t\in[0,1]$, let $H(t)\colon\Gamma\to U(k)$ be the representation determined by $H(t)(a)\colonequals e^{i\pi t}I_k$. Then
\begin{equation}\label{eq:section-5-consequences-display-01}
H(t)(a^n)=e^{i\pi tn}I_k
\end{equation}
for every $n\in\mathbb Z$. We have $H(0)=\varphi$ and $H(1)=\psi$. For each $n\in\mathbb Z$, the map $t\mapsto H(t)(a^n)$ is norm continuous. Thus, for every finite $F_1\supseteq F_0^2$ and every $\varepsilon_1>0$, the path $t\mapsto H(t)|_{F_1^2}$ is a homotopy from $\varphi|_{F_1^2}$ to $\psi|_{F_1^2}$ in $\qrep(F_1,\varepsilon_1;k)$.

Let $0<\eta\leqslant1$. Suppose that an integer $\ell\geqslant0$, a map $q'\colon F_0^2\to U(\ell)$, and a unitary $u\in U(k+\ell)$ satisfy
\begin{equation}\label{eq:optimal-order-z-comparison}
\bigl\|u\bigl(\varphi(a)\oplus q'(a)\bigr)u^*-\bigl(\psi(a)\oplus q'(a)\bigr)\bigr\|<\eta.
\end{equation}
Since $\operatorname{Tr}(\varphi(a))=k$ and $\operatorname{Tr}(\psi(a))=-k$, we have $2k<(k+\ell)\eta$ by Lemma \ref{lem:common-summand-trace}. Since $\eta\leqslant1$, we obtain
\begin{equation}\label{eq:optimal-dimension}
\ell>\frac{2k}{\eta}-k\geqslant\frac{k}{\eta}.
\end{equation}
\end{eg}


\begin{thebibliography}{BOCLR08}
\raggedright

\bibitem[AP15]{AP2015}
G. Arzhantseva and L. P\u{a}unescu.
\newblock Almost commuting permutations are near commuting permutations.
\newblock \emph{J. Funct. Anal.} \textbf{269} (2015), no. 3, 745--757.
\newblock \href{https://doi.org/10.1016/j.jfa.2015.02.013}{doi:10.1016/j.jfa.2015.02.013}.

\bibitem[BLM23]{BLM2023}
O. Becker, A. Lubotzky, and J. Mosheiff.
\newblock Testability in group theory.
\newblock \emph{Israel J. Math.} \textbf{256} (2023), no. 1, 61--90.
\newblock \href{https://doi.org/10.1007/s11856-023-2503-y}{doi:10.1007/s11856-023-2503-y}.

\bibitem[BOCLR08]{BOCLR}
M. Ben-Or, D. Coppersmith, M. Luby, and R. Rubinfeld.
\newblock Non-Abelian homomorphism testing, and distributions close to their self-convolutions.
\newblock \emph{Random Structures Algorithms} \textbf{32} (2008), no. 1, 49--70.
\newblock \href{https://doi.org/10.1002/rsa.20182}{doi:10.1002/rsa.20182}.

\bibitem[Bla06]{Blackadar2006}
B. Blackadar.
\newblock \emph{Operator Algebras: Theory of $C^*$-Algebras and von Neumann Algebras}.
\newblock Encyclopaedia of Mathematical Sciences, vol. 122, Springer, Berlin, 2006.
\newblock \href{https://doi.org/10.1007/3-540-28517-2}{doi:10.1007/3-540-28517-2}.

\bibitem[BLR93]{BLR1993}
M. Blum, M. Luby, and R. Rubinfeld.
\newblock Self-testing/correcting with applications to numerical problems.
\newblock \emph{J. Comput. System Sci.} \textbf{47} (1993), no. 3, 549--595.
\newblock \href{https://doi.org/10.1016/0022-0000(93)90044-W}{doi:10.1016/0022-0000(93)90044-W}.

\bibitem[CD18]{CD2018}
J. R. Carri\'on and M. Dadarlat.
\newblock Almost flat $K$-theory of classifying spaces.
\newblock \emph{J. Noncommut. Geom.} \textbf{12} (2018), no. 2, 407--438.
\newblock \href{https://doi.org/10.4171/JNCG/281}{doi:10.4171/JNCG/281}.

\bibitem[CE76]{ChoiEffros1976}
M.-D. Choi and E. G. Effros.
\newblock The completely positive lifting problem for $C^*$-algebras.
\newblock \emph{Ann. of Math. (2)} \textbf{104} (1976), no. 3, 585--609.
\newblock \href{https://doi.org/10.2307/1970968}{doi:10.2307/1970968}.

\bibitem[CGM90]{CGM1990}
A. Connes, M. Gromov, and H. Moscovici.
\newblock Conjecture de Novikov et fibr\'es presque plats.
\newblock \emph{C. R. Acad. Sci. Paris S\'er. I Math.} \textbf{310} (1990), no. 5, 273--277.
\newblock \href{https://mathscinet.ams.org/mathscinet/relay-station?mr=1042862}{MR1042862}.

\bibitem[Cun77]{Cuntz1977}
J. Cuntz.
\newblock Simple $C^*$-algebras generated by isometries.
\newblock \emph{Comm. Math. Phys.} \textbf{57} (1977), no. 2, 173--185.
\newblock \href{https://doi.org/10.1007/BF01625776}{doi:10.1007/BF01625776}.

\bibitem[Cun81]{Cuntz1981}
J. Cuntz.
\newblock $K$-theory for certain $C^*$-algebras.
\newblock \emph{Ann. of Math. (2)} \textbf{113} (1981), no. 1, 181--197.
\newblock \href{https://doi.org/10.2307/1971137}{doi:10.2307/1971137}.

\bibitem[Dad00]{Dadarlat2000}
M. Dadarlat.
\newblock Approximate unitary equivalence and the topology of $\operatorname{Ext}(A,B)$.
\newblock In \emph{$C^*$-Algebras} (M\"unster, 1999), edited by J. Cuntz and S. Echterhoff, Springer, Berlin, 2000, pp. 42--60.
\newblock \href{https://doi.org/10.1007/978-3-642-57288-3_3}{doi:10.1007/978-3-642-57288-3\_3}.

\bibitem[Dad12]{Dadarlat2012}
M. Dadarlat.
\newblock Group quasi-representations and index theory.
\newblock \emph{J. Topol. Anal.} \textbf{4} (2012), no. 3, 297--319.
\newblock \href{https://doi.org/10.1142/S1793525312500148}{doi:10.1142/S1793525312500148}.

\bibitem[Dad14]{Dadarlat2014}
M. Dadarlat.
\newblock Group quasi-representations and almost flat bundles.
\newblock \emph{J. Noncommut. Geom.} \textbf{8} (2014), no. 1, 163--178.
\newblock \href{https://doi.org/10.4171/JNCG/152}{doi:10.4171/JNCG/152}.

\bibitem[DG26]{DG2025}
M. Dadarlat and F. Glebe.
\newblock On Chern classes of almost representations.
\newblock \emph{Proc. Lond. Math. Soc. (3)} \textbf{133} (2026), no. 5, article e70243.
\newblock \href{https://doi.org/10.1112/plms.70243}{doi:10.1112/plms.70243}.

\bibitem[STY02]{STY2002}
G. Skandalis, J.-L. Tu, and G. Yu.
\newblock The coarse Baum--Connes conjecture and groupoids.
\newblock \emph{Topology} \textbf{41} (2002), no. 4, 807--834.
\newblock \href{https://doi.org/10.1016/S0040-9383(01)00004-0}{doi:10.1016/S0040-9383(01)00004-0}.

\bibitem[Sti55]{Stinespring1955}
W. F. Stinespring.
\newblock Positive functions on $C^*$-algebras.
\newblock \emph{Proc. Amer. Math. Soc.} \textbf{6} (1955), no. 2, 211--216.
\newblock \href{https://doi.org/10.1090/S0002-9939-1955-0069403-4}{doi:10.1090/S0002-9939-1955-0069403-4}.

\bibitem[TWW17]{TWW2017}
A. Tikuisis, S. White, and W. Winter.
\newblock Quasidiagonality of nuclear $C^*$-algebras.
\newblock \emph{Ann. of Math. (2)} \textbf{185} (2017), no. 1, 229--284.
\newblock \href{https://doi.org/10.4007/annals.2017.185.1.4}{doi:10.4007/annals.2017.185.1.4}.

\bibitem[Tu99]{Tu1999}
J.-L. Tu.
\newblock La conjecture de Baum--Connes pour les feuilletages moyennables.
\newblock \emph{K-Theory} \textbf{17} (1999), no. 3, 215--264.
\newblock \href{https://doi.org/10.1023/A:1007744304422}{doi:10.1023/A:1007744304422}.

\bibitem[Voi83]{Voiculescu1983}
D. Voiculescu.
\newblock Asymptotically commuting finite rank unitary operators without commuting approximants.
\newblock \emph{Acta Sci. Math. (Szeged)} \textbf{45} (1983), nos. 1--4, 429--431.
\newblock \href{https://acta.bibl.u-szeged.hu/14910/}{University of Szeged archive}.

\bibitem[WWY26]{WWY92}
S. Weinberger, J. Wu, and G. Yu.
\newblock Classifying quasi-representations of groups via their characters.
\newblock Preprint, 2026. \href{https://arxiv.org/abs/2610.17196v1}{arXiv:2610.17196v1} [math.KT].

\bibitem[Wil26]{Willett2026}
R. Willett.
\newblock \emph{Conditional representation stability, classification of $*$-homomorphisms, and relative eta invariants}.
\newblock Forthcoming in \emph{Memoirs of the European Mathematical Society}.
\newblock Preprint, 2024, revised 2026. \href{https://arxiv.org/abs/2408.13350v3}{arXiv:2408.13350v3} [math.GR].

\bibitem[WY20]{WY2020}
R. Willett and G. Yu.
\newblock \emph{Higher Index Theory}.
\newblock Cambridge Studies in Advanced Mathematics, vol. 189, Cambridge University Press, Cambridge, 2020.
\newblock \href{https://doi.org/10.1017/9781108867351}{doi:10.1017/9781108867351}.

\bibitem[Yu00]{Yu2000}
G. Yu.
\newblock The coarse Baum--Connes conjecture for spaces which admit a uniform embedding into Hilbert space.
\newblock \emph{Invent. Math.} \textbf{139} (2000), no. 1, 201--240.
\newblock \href{https://doi.org/10.1007/s002229900032}{doi:10.1007/s002229900032}.

\end{thebibliography}
\end{document}